\documentclass[a4paper]{amsart}
\pdfoutput=1
\usepackage{mathtools}
\usepackage{amssymb}
\usepackage[shortlabels]{enumitem}
\usepackage{etoolbox}
\usepackage{xcolor}
\definecolor{darkorange}{RGB}{230,110,0}

\definecolor{teal}{RGB}{0,130,110}
\usepackage{accents}
\newcommand{\lch}{\accentset{\leftarrow}{c}}
\newcommand{\rch}{\accentset{\rightarrow}{c}}
\usepackage{microtype}
\usepackage[margin=1in]{geometry}
\usepackage[utf8]{inputenc}
\usepackage[pagebackref, bookmarks=true, colorlinks=true, linkcolor=blue, citecolor=blue, urlcolor=blue]{hyperref}
\usepackage{cleveref}
\usepackage{lineno}

\usepackage{aliascnt}
\numberwithin{equation}{section}
\newtheorem{theorem}{Theorem}[section]
\crefname{theorem}{Theorem}{Theorems}\Crefname{theorem}{Theorem}{Theorems}
\crefname{section}{Section}{Sections}\crefname{subsection}{Section}{Sections}
\newcommand{\newsharedtheorem}[2]{%
  \newaliascnt{#1}{theorem}\newtheorem{#1}[#1]{#2}\aliascntresetthe{#1}%
  \crefname{#1}{#2}{#2s}\Crefname{#1}{#2}{#2s}}
\newsharedtheorem{proposition}{Proposition}
\newsharedtheorem{lemma}{Lemma}
\theoremstyle{definition}
\newsharedtheorem{definition}{Definition}
\theoremstyle{remark}
\newsharedtheorem{remark}{Remark}
\makeatletter
\newcommand{\itemsin}[1]{\AtBeginEnvironment{#1}{\crefalias{enumi}{#1}\def\p@enumi{\csname the#1\endcsname}}}
\makeatother
\itemsin{theorem}\itemsin{proposition}\itemsin{corollary}\itemsin{lemma}\itemsin{definition}
\usepackage{refcount}
\makeatletter
\def\itemcref@letter#1#{\itemcref@grab}%
\def\itemcref@grab#1#2\relax{#1}
\newcommand{\itemcref}[1]{\edef\itemcref@ref{\getrefnumber{#1}}\hyperref[#1]{\expandafter\itemcref@letter\itemcref@ref{}\relax}}
\makeatother

\newcommand{\bbC}{\mathbb{C}}
\newcommand{\bbZ}{\mathbb{Z}}
\newcommand{\mfh}{\mathfrak{h}}
\newcommand{\mfg}{\mathfrak{g}}
\newcommand{\mfn}{\mathfrak{n}}
\newcommand{\mcG}{\mathcal{G}}
\newcommand{\mcH}{\mathcal{H}}
\newcommand{\mcN}{\mathcal{N}}
\newcommand{\mcB}{\mathcal{B}}
\newcommand{\mcC}{\mathcal{C}}
\newcommand{\mcS}{\mathcal{S}}
\newcommand{\mcL}{\mathcal{L}}
\newcommand{\mcI}{\mathcal{I}}
\newcommand{\mcO}{\mathcal{O}}
\newcommand{\mcV}{\mathcal{V}}
\newcommand{\oA}{\overline{\mathcal{A}}}
\newcommand{\bfi}{\mathbf{i}}
\newcommand{\bx}{\mathbf{x}}
\newcommand{\bb}{\mathbf{b}}
\newcommand{\bm}{\mathbf{m}}
\newcommand{\bd}{\mathbf{d}}
\newcommand{\be}{\mathbf{e}}
\newcommand{\bv}{\mathbf{v}}
\newcommand{\bone}{\mathbf{1}}
\newcommand{\tB}{\widetilde{B}}
\newcommand{\Kil}[2]{\langle #1, #2\rangle}
\newcommand{\rr}{{\rm r}}
\newcommand{\cc}{{\rm c}}
\newcommand{\ex}{{\rm ex}}
\newcommand{\fr}{{\rm fr}}
\newcommand{\len}{\operatorname{len}}
\newcommand{\newword}[1]{\textbf{\emph{#1}}}

\newcommand{\expM}{Q}
\newcommand{\dipMat}{D}
\newcommand{\wtM}{P}
\newcommand{\Cas}{\mathsf t}
\newcommand{\toric}{\Pi}
\newcommand{\stdOm}{\Omega^{\mathrm{std}}}
\newcommand{\bgam}{\boldsymbol\gamma}
\newcommand{\Tstd}{\mathcal{T}_{\bfi}}

\begin{document}
\title{Cluster structures for aperiodic Belavin--Drinfeld pairs}
\author{Salvatore Stella}
\address{Universit\`a degli Studi dell'Aquila, Dipartimento di Ingegneria e Scienze dell'Informazione e Matematica, Via Vetoio, 67100 L'Aquila, Italy}
\email{salvatore.stella@univaq.it}
\thanks{Salvatore Stella was partially supported by PRIN 20223FEA2E and INdAM/GNSAGA}
\date{\today}

\begin{abstract}
  We prove the conjecture of Gekhtman, Shapiro and Vainshtein about cluster structures compatible with Belavin--Drinfeld Poisson brackets for every aperiodic pair of every simply connected simple complex algebraic group, uniformly in the type.
  The cluster structure is the one defined by the BD word seeds of Eisner and Stella.
  We show that the rational map of Gekhtman, Shapiro and Vainshtein underlying these seeds is birational, by factoring it into explicit volume-preserving automorphisms of complements of Bruhat divisors, one for each arrow of the pair.
  The same factorization, together with a single mutation which crosses the divisor, proves by induction that the cluster structure is regular and complete.
\end{abstract}
\maketitle

\section{Introduction}
\label{sec: intro}

Let~$\mcG$ be a simply connected simple complex algebraic group of rank $r$.
The field $\bbC(\mcG)$ of rational functions on $\mcG$ carries a natural cluster structure \cite{BFZ03} with some remarkable properties.
In particular, each extended cluster in it consists of functions on $\mcG$ that are pairwise log-canonical with respect to the standard Poisson--Lie structure on the group \cite[Theorem~4.18]{MR2683456}.
In other words, the two structures are \emph{compatible}.
Moreover, this cluster structure is \emph{regular} and \emph{complete}, i.e.\ its upper cluster algebra coincides with $\bbC[\mcG]$ \cite[Theorem~B.1]{QY25}.

As the name suggests, the standard one is not the only Poisson--Lie structure on $\mcG$.
These are related to quasitriangular solutions of the classical Yang--Baxter equation on $\mathrm{Lie}(\mcG)$, which were classified by Belavin and Drinfeld \cite{BD98}.
The solutions come in continuous families, the Belavin--Drinfeld classes, indexed by some combinatorial data, which we encode as \emph{BD maps} $\gamma_\bullet:\Gamma_\bullet\to\Gamma$ between subsets of the set $\Gamma$ of simple roots.
Gekhtman, Shapiro and Vainshtein conjectured \cite[Conjecture~3.2]{MR2978758} that for each class there is a single cluster structure on $\mcG$ compatible with all the Poisson--Lie structures in it.

In its most general form \cite{2019arXiv190202902G}, \cite[p.~2]{gekhtman2023unifiedapproachexoticcluster}, their conjecture deals with the Poisson brackets defined by pairs of BD maps, rather than only with Poisson--Lie structures.
A pair~$\gamma=(\gamma_{\rr},\gamma_{\cc})$, together with some Cartan data $s$ in a non-empty affine space $\mcS(\gamma)$ determined by $\gamma$ (\cref{sec: BD}), defines a Poisson bracket $\{\cdot,\cdot\}_{\gamma,s}$ on $\mcG$, where~$\gamma_{\rr}$ and $\gamma_{\cc}$ govern the behavior under left and right multiplication, respectively.
For every such bracket, the conjecture asks for a compatible, possibly generalized, cluster structure on $\mcG$ which is regular and complete, generalized cluster structures being expected only for pairs which are not \emph{aperiodic} (\cref{def: aperiodic}).
For an aperiodic pair $\gamma$, it posits, in the formulation of \cite{ES}, a cluster structure $\mcC_\gamma$ on~$\mcG$ with the following properties.
\begin{enumerate}[(i)]
  \item The number of frozen variables is $2r-|\Gamma_{\rr}|-|\Gamma_{\cc}|$, and the exchange matrices have full rank.
  \item $\mcC_\gamma$ is regular and complete.
  \item The global toric action on $\mcC_\gamma$ is generated by the action of $\mcH_{\gamma_{\rr}}\times\mcH_{\gamma_{\cc}}$ by left and right multiplication.
  Here $\mcH_{\gamma_\bullet}$ is the identity component of the subgroup of the maximal torus on which the characters~$\alpha$ and~$\gamma_\bullet(\alpha)$ agree for every $\alpha\in\Gamma_\bullet$.
  \item $\mcC_\gamma$ is compatible with $\{\cdot,\cdot\}_{\gamma,s}$ for every $s\in\mcS(\gamma)$.
  \item The Poisson brackets compatible with $\mcC_\gamma$ are exactly the brackets $q\{\cdot,\cdot\}_{\gamma,s}+\toric_\Xi$, where $q\in\bbC$, $s\in\mcS(\gamma)$, and $\toric_\Xi$ is a bivector field built from the infinitesimal action of $\mcH_{\gamma_{\rr}}\times\mcH_{\gamma_{\cc}}$.
\end{enumerate}
Property (v) extends that of \cite{MR2978758}, which only concerns Poisson--Lie brackets \cite[Remark~9.3]{ES}.

In this paper we prove this conjecture uniformly, for every aperiodic pair of every $\mcG$, using the candidate seeds for $\mcC_\gamma$ given in \cite{ES}.
Let~$\Sigma(\bfi)$ be the seed of \cite[Theorem~2.10]{BFZ03} attached to a double reduced word $\bfi$, whose cluster variables are generalized minors.
The \emph{BD word seed} $\Sigma_\gamma(\bfi)$ of \cite[Definition~3.5]{ES} is obtained from $\Sigma(\bfi)$ by making one frozen variable exchangeable for each root in $\Gamma_{\rr}\sqcup\Gamma_{\cc}$, correcting the exchange matrix, multiplying each minor by a monomial in the minors made exchangeable, and composing the resulting functions with~$h_\gamma^{-1}$, where $h_\gamma$ is the rational map of \cite[Section~3.1]{gekhtman2023unifiedapproachexoticcluster}.
This needs $h_\gamma$ to be birational.
As $h_\gamma$ is built from iterates of the BD maps, this is not clear a priori, and it is the first main difficulty.
Once~$h_\gamma$ is birational, the seeds of different words are related by mutations \cite[Corollary~3.16]{ES}, so that they define a single cluster structure $\mcC_\gamma$.
The second main difficulty is to show that $\mcC_\gamma$ is complete.
We overcome both by induction, removing one root at a time from $\Gamma_{\rr}$ or~$\Gamma_{\cc}$.
Our result extends those for $SL_N$ \cite{gekhtman2023unifiedapproachexoticcluster}, for $Sp_{2n}$, obtained by folding \cite[Theorem~1.2]{ES}, and in every type for the \emph{simple} pairs \mbox{\cite[Theorem~1.1]{SZ}}, where $h_\gamma$ is explicit and easy to invert.

\subsection*{Main results}
We call the elements of the disjoint union of the graphs of $\gamma_{\rr}$ and $\gamma_{\cc}$ the \emph{arrows} of $\gamma$, the \emph{row} and the \emph{column} arrows respectively.
The alternating map of \cref{sec: BD} sends an arrow $a:\alpha\to\beta$ to the arrow of the other kind whose source is the image $\beta^*$ of $\beta$ under the opposition involution of $\Gamma$, if there is one.
The pair $\gamma$ is aperiodic if this map has no periodic points.
An arrow is \emph{initial} if it is not in the image of the alternating map.
Every non-empty aperiodic pair has one, and deleting an arrow from an aperiodic pair gives an aperiodic pair~$\gamma\setminus\{a\}$.
To an arrow $a$ we attach the frozen minor $\Delta_a$ of~$\Sigma(\bfi)$ which becomes exchangeable in $\Sigma_\gamma(\bfi)$ because of $a$, and the open set~$\mcG_a:=\{\Delta_a\neq0\}$, the complement of a Bruhat divisor.

\begin{theorem}
  \label{thm: h}
  Let $\gamma$ be an aperiodic BD pair of $\mcG$.
  \begin{enumerate}[(a)]
    \item If $a$ is an initial arrow of $\gamma$, then $h_\gamma=S_a\circ h_{\gamma\setminus\{a\}}$, where $S_a$ is an automorphism of the variety $\mcG_a$ which is given by an explicit formula and preserves $\Delta_a$ and the invariant volume form (\cref{prop: deletion}).
    \item The map $h_\gamma$ is birational, it preserves the invariant volume form of $\mcG$, and it is a Poisson map from $(\mcG,\{\cdot,\cdot\}_{(0,0),s})$ to $(\mcG,\{\cdot,\cdot\}_{\gamma,s})$ for every $s\in\mcS(\gamma)$ (\cref{thm: birational}).
  \end{enumerate}
\end{theorem}

The automorphism $S_a$ multiplies $U\in\mcG_a$ on the left if $a$ is a row arrow, and on the right if it is a column arrow, by a unipotent element which depends only on the image of $U$ in a partial flag variety.
Birationality of $h_\gamma$ was known in the cases recalled above.
Liu and Voloshyn proved that an analogous map on matrices is birational for every aperiodic pair, with a recursive inverse, and observed that their argument extends to reductive groups \cite[Proposition~5.11 and Remarks~5.12--5.13]{LV26}.
Our proof instead factors $h_\gamma$ into volume-preserving automorphisms of the complements $\mcG_a$, which we use again for (ii).

\begin{theorem}
  \label{thm: main}
  Let $\gamma$ be an aperiodic BD pair of $\mcG$.
  The BD word seeds $\Sigma_\gamma(\bfi)$ of all double reduced words~$\bfi$ are seeds of a single cluster structure $\mcC_\gamma$ on $\mcG$, which satisfies (i)--(v) (\cref{thm: structure,thm: complete}).
\end{theorem}

Beyond the known cases recalled above, the theorem is new in types $B_n$ with $n\ge4$, $D_n$ and $E_n$.
All the aperiodic pairs of type $F_4$ are simple \cite[Proposition~9.1]{SZ}, and so are those of type~$B_3$, by a direct check, and the only BD pair of type $G_2$ is the standard one.
The bracket $\{\cdot,\cdot\}_{\gamma,s}$ is Poisson--Lie only if~$\gamma_{\cc}=\gamma_{\rr}^{-1}$ \cite[Remark~5.5]{ES}.
If the opposition involution is trivial, as it is outside types~$A_n$,~$D_{2m+1}$ and $E_6$, any such pair other than $(0,0)$ has a two-cycle in the alternating map.

\subsection*{Outline of the proofs}
Properties (i), (iii), (iv) and (v) are obtained as in \cite{SZ}.
We show that, after a unimodular change of coordinates, each column of the exchange matrix of $\Sigma_\gamma(\bfi)$ depends on at most one arrow (\cref{prop: columns}).
The identities which give compatibility and homogeneity then only involve one arrow at a time, and for a single arrow they are proved in \cite{SZ}.
Property (v) follows from the classification of \cite[Theorem~9.1]{ES}.

Property (ii) is proved by induction on the number of arrows, starting from the standard case \cite{QY25}.
Let $a$ be an initial arrow and $\delta:=\gamma\setminus\{a\}$.
Composed with $S_a$, each cluster variable of $\Sigma_\gamma(\bfi)$ becomes the corresponding variable of $\Sigma_\delta(\bfi)$ times a power of $\Delta_a$.
The variable $\Delta_a$ is exchangeable in the first seed and frozen in the second.
By induction, and as $S_a$ is an automorphism of $\mcG_a$, the Laurent rings of~$\Sigma_\gamma(\bfi)$ and of its neighbors in all directions but~$\Delta_a$, with frozen variables kept polynomial, intersect in~$\bbC[\mcG][\Delta_a^{-1}]$ (\cref{prop: localized}).
It remains to control the divisor $\Delta_a=0$, and this is the role of the mutation at~$\Delta_a$.
For a suitable word~$\bfi$ we show that the cluster obtained by this mutation gives an \'etale chart~$\Tstd\to\mcG$, where $\Tstd$ is the torus of $\Sigma(\bfi)$.
Its image meets the divisor in a dense subset (\cref{prop: chart}).
So every regular function is a Laurent polynomial in the mutated cluster, and a pole along the divisor would be visible on~$\Tstd$, which gives~(ii).

\subsection*{Organization}
\Cref{sec: conventions} fixes conventions.
\Cref{sec: h} writes $h_\gamma$ in terms of Bruhat coordinates and proves \cref{thm: h}.
\Cref{sec: seeds} recalls the BD word seeds, computes the columns of their exchange matrices, and proves (i), (iii), (iv) and (v).
\Cref{sec: deletion} compares the seeds of $\gamma$ and of $\gamma\setminus\{a\}$, \cref{sec: chart} constructs the chart at an initial arrow, and \cref{sec: complete} proves (ii).

\subsection*{Acknowledgments}
The author thanks Michael Gekhtman, Michael Shapiro, Alek Vainshtein and Dmitriy Voloshyn for stimulating conversations.
This work grew out of the joint work with Idan Eisner and Margherita Zannoni \cite{ES,SZ}, to whom the author is also grateful.

\section{Conventions}
\label{sec: conventions}
Our conventions are mostly  those of \cite[Section~2]{ES}, which we recall.
We work over~$\bbC$.
For integers~$m,n$ we write $[m,n]:=\{m,\dots,n\}$, which is empty if $n<m$; and for $v\in\bbZ$, $[v]_+:=\max(v,0)$.
For a vector $\bv$ with integer entries, $[\bv]_+$ is defined entrywise.

\subsection{Cluster algebras}
\label{sec: cluster conventions}
As in \cite{BFZ03}, our exchange matrices are \emph{tall}.
A \newword{seed} is a pair $(\bx,\tB)$ of an \newword{extended cluster}, a family $\bx=(x_k)_{k\in \mcI}$ of algebraically independent generators of a field, and an \newword{exchange matrix}~$\tB$.
Its finite index set $\mcI=\mcI_\ex\sqcup \mcI_\fr$ is partitioned into exchangeable and frozen indices; we call anything indexed by $\mcI$ exchangeable or frozen according to its index.
The matrix~$\tB=(b_{k\ell})_{k\in \mcI,\ell\in \mcI_\ex}$ has integer entries and skew-symmetrizable principal part $B=(b_{k\ell})_{k,\ell\in \mcI_\ex}$.
For a column vector $\bv=(v_k)_{k\in\mcI}\in\bbZ^\mcI$ we write $\bx^\bv:=\prod_{k\in\mcI}x_k^{v_k}$.
The \newword{mutation} in direction $k\in \mcI_\ex$ replaces $x_k$ by $x'_k$ with
\begin{equation}
  \label{eq: exchange}
  x_k x'_k=\bx^{[\bb_k]_+}+\bx^{[-\bb_k]_+},
\end{equation}
where $\bb_k$ is the $k$-th column of $\tB$, and $\tB$ by the matrix $\mu_k(\tB)=(b'_{\ell m})$ given by
\begin{equation}
  \label{eq: matrix mutation}
  b'_{\ell m}=
  \begin{cases}
    -b_{\ell m} & \text{if $\ell=k$ or $m=k$;}\\
    b_{\ell m}+b_{\ell k}[b_{km}]_++[-b_{\ell k}]_+b_{km} & \text{otherwise.}
  \end{cases}
\end{equation}
We write $\mu_k(\bx)$ for the new extended cluster and $\mu_k(\bx,\tB)=(\mu_k(\bx),\mu_k(\tB))$ for the new seed; the mutation class of $(\bx,\tB)$ is the \newword{cluster structure} it defines, and the elements of its extended clusters are its \newword{cluster variables}.
For an extended cluster $\bx$ let $\mcL(\bx)$ be the ring of Laurent polynomials in the exchangeable variables of $\bx$ with coefficients polynomials in the frozen ones, and $\mcL^\times(\bx)$ the ring of Laurent polynomials in all the variables of $\bx$.
The \newword{upper cluster algebra} $\oA:=\oA(\bx)$ is the intersection of the rings $\mcL(\bx')$ over the extended clusters $\bx'$ mutation equivalent to $\bx$; it only depends on the cluster structure defined by $(\bx,\tB)$.
By the Laurent phenomenon \cite[proof of Proposition~11.2]{FZ02}, the cluster variables lie in~$\oA$.
If $\tB$ has full rank, $\oA(\bx)$ equals the \newword{upper bound} $\mcL(\bx)\cap\bigcap_{k\in \mcI_\ex}\mcL(\mu_k(\bx))$: this is~\cite[Corollary~1.9]{BFZ03} when frozen variables are inverted, and \cite[Theorem~3.11]{10.1112/plms.12086} in general.
A cluster structure on an irreducible variety $\mcG$ is one whose extended clusters generate $\bbC(\mcG)$.
It is \newword{regular} if all cluster variables are regular functions on $\mcG$, and \newword{complete} if $\oA=\bbC[\mcG]$; a complete cluster structure is regular.

A Poisson bracket on the field generated by $\bx$ is \newword{log-canonical} with respect to $\bx$ if ${\{x_k,x_\ell\}=\omega_{k\ell}x_kx_\ell}$ with $\omega_{k\ell}\in\bbC$ for all $k,\ell\in\mcI$, and \newword{compatible} with a cluster structure if it is log-canonical with respect to every extended cluster.
If the bracket is log-canonical in $\bx$, with coefficient matrix $\Omega=(\omega_{k\ell})$, and
\begin{equation}
  \label{eq: compatibility}
  \sum_{m\in\mcI}b_{m\ell}\,\omega_{mk}=\delta_{k\ell}\,\kappa_\ell
  \qquad(k\in\mcI,\ \ell\in \mcI_\ex)
\end{equation}
for some non-zero $\kappa_\ell\in\bbC$, then $\tB$ has full rank, and the bracket is compatible with the cluster structure of~$(\bx,\tB)$ by \cite[Theorem~4.5 and (4.4) in its proof]{MR2683456}.
An integer matrix $\wtM$ with rows indexed by~$\mcI$ and $q$ columns defines the \newword{local toric action} $x_k\mapsto x_k\prod_jt_j^{\wtM_{kj}}$ of $(\bbC^*)^q$ on the field generated by $\bx$; its rank is the rank of~$\wtM$.
It is a \newword{global toric action} if every cluster variable of every seed mutation equivalent to $(\bx,\tB)$ is homogeneous for it.
This holds if and only if $\tB^T\wtM=0$ \cite[Lemma~5.3, applied to each column of~$\wtM$]{MR2683456}; so if $\tB$ has full rank, the rank of a global toric action is at most~$|\mcI_\fr|$.
In case of equality the columns of $\wtM$ span the kernel of $\tB^T$ over $\mathbb{Q}$, so, taking roots in $\bbC^*$, the action realizes every rescaling of $\bx$ given by a global toric action; in this sense it \newword{generates} the global toric action.

\subsection{Lie theory}
\label{sec: Lie}
We follow the conventions of \cite[Section~1.1]{FZ99}; see \cite{Spr98} for the general theory.
Let~$\mcG$ be a simply connected simple complex algebraic group of rank $r$ with Lie algebra~$\mfg$.
We fix a maximal torus $\mcH$, with Lie algebra $\mfh$, and a pinning: a set $\Gamma$ of simple roots and, for $\alpha\in\Gamma$, the simple coroot~${\alpha^\vee\in\mfh}$ and Chevalley generators $E_\alpha,F_\alpha$ with $[E_\alpha,F_\alpha]=\alpha^\vee$.
We write $\lambda(\xi)$ for the pairing of~${\lambda\in\mfh^*}$ and~${\xi\in\mfh}$, and $\varpi_\alpha$ for the fundamental weights.
We index the Cartan matrix by $\Gamma$: its entry in row $\alpha$ and column $\beta$ is $\beta(\alpha^\vee)$.
We use the simple roots themselves as labels; $\alpha$, $\beta$, $\zeta$, possibly with primes, denote simple roots, and $\theta$ a positive root.

\emph{Subgroups.}
Let $\mfn_\pm$ be the nilpotent subalgebras spanned by the positive, resp.\ negative, root vectors, let~$\mcN_\pm=\exp\mfn_\pm$ be the corresponding maximal unipotent subgroups, and let~$\mcB_\pm=\mcH\mcN_\pm$ be the opposite Borel subgroups.
We usually denote elements of~$\mcG$ by capital letters, and elements of~$\mcH$, $\mcB_\pm$ and~$\mcN_\pm$ by the lowercase letters~$y$, $b$ and~$n$, with primes or subscripts if needed.
For $K\subseteq\Gamma$, let $\mcG^K$ be the Levi subgroup generated by $\mcH$ and the one-parameter subgroups $\exp({z} E_{\alpha})$ and~$\exp({z} F_{\alpha})$ for $\alpha\in K$; we write~$\mcN_\pm^K=\mcN_\pm\cap\mcG^K$ and $\mcB_\pm^K=\mcB_\pm\cap\mcG^K$.
For $J\subseteq\Gamma$ let $\mcN(J)$ be the product, in any order, of the \newword{root subgroups}~$\exp\mfg_{\theta}$ of the positive roots~$\theta$ whose support meets~$J$, where $\mfg_{\theta}\subseteq\mfg$ is the root space of~$\theta$ \cite[Proposition~8.2.3 and Lemma~8.2.2]{Spr98}.
Then $\mcN_+=\mcN_+^K\ltimes\mcN(\Gamma\setminus K)$, and we write $\pi_K\colon\mcN_\pm\to\mcN_\pm^K$ for the projection, whose kernel is $\mcN(\Gamma\setminus K)$ on~$\mcN_+$ and the analogous product of negative root subgroups on~$\mcN_-$; so every~${n\in\mcN_+}$ is uniquely~${n=n'\,\pi_K(n)}$ with~${n'\in\mcN(\Gamma\setminus K)}$.
The kernel~$\mcN(\Gamma\setminus K)$ of~$\pi_K$ is the unipotent radical of the parabolic subgroup~$\mcG^K\mcN_+$ \cite[Theorem~8.4.3]{Spr98}; in particular it is normalized by~$\mcG^K$.
Finally, $\pi_K\circ\pi_{K'}=\pi_{K\cap K'}$.

\emph{The Weyl group.}
Let $N_\mcG(\mcH)$ be the normalizer of~$\mcH$ in~$\mcG$, and $W=N_\mcG(\mcH)/\mcH$ be the Weyl group.
It is generated by the simple reflections $s_{\alpha}$, with length function $\len$ and longest element $w_0$.
A \newword{reduced word} for $w\in W$ is a sequence $(\beta_1,\dots,\beta_m)$ of simple roots with $w=s_{\beta_1}\cdots s_{\beta_m}$ and $m=\len(w)$.
For~${w\in W}$ let~${\overline{w}\in\mcG}$ be the representative of \cite[Section~1.4]{FZ99}: $\overline{s_{\alpha}}:=\exp(-E_{\alpha})\exp(F_{\alpha})\exp(-E_{\alpha})$, and $\overline{uv}=\overline{u}\,\overline{v}$ whenever~${\len(uv)=\len(u)+\len(v)}$.
For~${K\subseteq\Gamma}$, $w_0^K$ is the longest element of the Weyl group of~$\mcG^K$, the subgroup of~$W$ generated by the~$s_{\alpha}$ with~${\alpha\in K}$.
Let $\alpha\mapsto\alpha^*$ be the opposition involution of~$\Gamma$ defined by~$w_0(\alpha)=-\alpha^*$; then $w_0\varpi_\alpha=-\varpi_{\alpha^*}$ and $\beta^*\big((\alpha^*)^\vee\big)=\beta(\alpha^\vee)$.

\emph{The invariant form.}
Fix a non-degenerate invariant symmetric bilinear form $\Kil{\cdot}{\cdot}$ on $\mfg$, and denote by the same symbol the induced forms on $\mfh$ and $\mfh^*$.
Then $\Kil{\alpha^*}{\alpha^*}=\Kil{\alpha}{\alpha}$, $\Kil{\alpha}{\varpi_\beta}=\frac12\Kil{\alpha}{\alpha}\,\delta_{\alpha\beta}$ and~$\frac12\Kil{\alpha}{\alpha}\,\beta(\alpha^\vee)=\Kil{\alpha}{\beta}$.
Let $\Cas\in\mfg\otimes\mfg$ be the Casimir element of~$\Kil{\cdot}{\cdot}$.
We have $\Cas=\Cas_0+\Cas_{-+}+\Cas_{+-}$ with $\Cas_0\in\mfh\otimes\mfh$, $\Cas_{-+}\in\mfn_-\otimes\mfn_+$, $\Cas_{+-}=\Cas_{-+}^{21}$, where $\Psi^{21}$ denotes $\Psi\in\mfg\otimes\mfg$ with its two tensor factors swapped.
If, for every positive root $\theta$, $e_{\pm\theta}$ are root vectors with $\Kil{e_\theta}{e_{-\theta}}=1$, then $\Cas_{-+}=\sum_\theta e_{-\theta}\otimes e_\theta$.

\emph{Generalized minors.}
Let $U\mapsto U^T$ be the anti-involution of $\mcG$ whose differential~${\xi\mapsto\xi^T}$ swaps $E_{\alpha}$ and $F_{\alpha}$ and fixes $\mfh$; then $\overline{w}^{\,T}=\overline{w}^{\,-1}$.
Every irreducible representation $V$ of $\mcG$ carries a non-degenerate symmetric bilinear form $(\cdot,\cdot)$ such that $(Uv,v')=(v,U^Tv')$ and distinct weight spaces are orthogonal.
Let $v_{\varpi_{\alpha}}$ be a highest weight vector of the fundamental representation $V(\varpi_{\alpha})$, normalized so that~$(v_{\varpi_{\alpha}},v_{\varpi_{\alpha}})=1$, and for~$w\in W$ let $v_{w\varpi_{\alpha}}:=\overline wv_{\varpi_{\alpha}}$, so that~$(v_{w\varpi_{\alpha}},v_{w\varpi_{\alpha}})=1$ as $\overline{w}^{\,T}=\overline{w}^{\,-1}$.
The weights~$w\varpi_{\alpha}$ for~$w\in W$ are the \newword{extremal weights} of~$V(\varpi_{\alpha})$, and~$v_{w\varpi_{\alpha}}$ depends only on the weight~$w\varpi_{\alpha}$, not on~$w$, since~$\overline{s_{\beta}}\,v_{\varpi_{\alpha}}=v_{\varpi_{\alpha}}$ for ${\beta}\neq {\alpha}$.
For extremal weights $\lambda^\rr,\lambda^\cc$ of $V(\varpi_{\alpha})$, the \newword{generalized minor} $\Delta_{\lambda^\rr,\lambda^\cc}$ of~\cite[Definition~1.4]{FZ99} is given by
\[
  \Delta_{\lambda^\rr,\lambda^\cc}(U)=(v_{\lambda^\rr},Uv_{\lambda^\cc}).
\]
A function $f$ on $\mcG$ is \newword{$\mcH$-homogeneous of bidegree} $(\lambda^\rr,\lambda^\cc)$ if $f(y_{\rr}Uy_{\cc})=y_{\rr}^{\lambda^\rr}y_{\cc}^{\lambda^\cc}f(U)$ for $y_{\rr},y_{\cc}\in\mcH$; for instance $\Delta_{\lambda^\rr,\lambda^\cc}$ has bidegree $(\lambda^\rr,\lambda^\cc)$.
For a function $f$ on $\mcG$ set $f^T(U):=f(U^T)$, so that $\Delta_{\lambda^\rr,\lambda^\cc}^T=\Delta_{\lambda^\cc,\lambda^\rr}$.
We will use the following standard facts from the representation theory of~$\mathfrak{sl}_2$.
Let $\lambda$ be an extremal weight of $V(\varpi_{\alpha})$ and ${\beta}\in\Gamma$.
If $\lambda(\beta^\vee)\ge0$ then $E_{\beta}v_\lambda=0$, and if $\lambda(\beta^\vee)\le0$ then $F_{\beta}v_\lambda=0$.
If $\lambda(\beta^\vee)=1$ then $F_{\beta}v_\lambda=v_{s_{\beta}\lambda}$ and $F_{\beta}^2v_\lambda=0$, and if $\lambda(\beta^\vee)=-1$ then $E_{\beta}v_\lambda=v_{s_{\beta}\lambda}$ and $E_{\beta}^2v_\lambda=0$.

\emph{Invariant vector fields.}
For $\xi\in\mfg$ and a function $f$ on $\mcG$ let
\[
  \partial^\rr_\xi f(U):=\tfrac{\mathrm{d}}{\mathrm{d}{z}}f(\exp({z}\xi)U)|_{{z}=0},
  \qquad
  \partial^\cc_\xi f(U):=\tfrac{\mathrm{d}}{\mathrm{d}{z}}f(U\exp({z}\xi))|_{{z}=0},
\]
and for $\Psi=\sum_u\xi_u\otimes\eta_u\in\mfg\otimes\mfg$ let $\Psi(f,g)^\rr:=\sum_u\partial^\rr_{\xi_u}f\,\partial^\rr_{\eta_u}g$, and similarly $\Psi(f,g)^\cc:=\sum_u\partial^\cc_{\xi_u}f\,\partial^\cc_{\eta_u}g$.

\emph{The volume form.}
We fix a non-zero differential form $\omega$ of top degree on $\mcG$ which is invariant under left and right translations; it exists and is unique up to a scalar, since right translations act on left-invariant forms of top degree by a character of~$\mcG$ (cf.~\cite[Proposition~4.4.2]{Spr98}), which is trivial as $\mcG$ is simple.
As~$\xi\mapsto\xi^T$ swaps $\mfg_\theta$ and $\mfg_{-\theta}$, the pullback of $\omega$ along $U\mapsto U^T$ is $(-1)^{\dim\mfn_+}\omega$.
We say that a rational map $\varphi:\mcG\dashrightarrow\mcG$ \newword{preserves the volume} if the pullback of $\omega$ along $\varphi$ is $\omega$.

\subsection{Belavin--Drinfeld data and Poisson brackets}
\label{sec: BD}
A \newword{BD map} is an injective map~$\gamma_\bullet:\Gamma_\bullet\subseteq\Gamma\to\Gamma$ which is an isometry for $\Kil{\cdot}{\cdot}$ and is nilpotent, i.e.\ for every $\alpha\in\Gamma_\bullet$ some $\gamma_\bullet^m(\alpha)$ is not in $\Gamma_\bullet$.
The BD map with~${\Gamma_\bullet=\emptyset}$ is denoted by~$0$.
BD maps appear as the components of a BD pair (defined below), so we write them with an index $\bullet\in\{\rr,\cc\}$, for row and column, and attach the same index to the objects built from them.
An unindexed $\gamma$ always denotes a pair.
The assignment $E_{\alpha}\mapsto E_{\beta}$, $F_{\alpha}\mapsto F_{\beta}$ for $\gamma_\bullet(\alpha)=\beta$ extends to an isomorphism between the semisimple subalgebras of $\mfg$ generated by the Chevalley generators of the roots in $\Gamma_\bullet$ and in $\gamma_\bullet(\Gamma_\bullet)$.
Precomposing with the orthogonal projection onto the first of them gives a linear endomorphism of $\mfg$, still denoted by~$\gamma_\bullet$, nilpotent on $\mfn_\pm$ and commuting with the transpose.
Its restrictions to $\mfn_\pm$ are homomorphisms of Lie algebras, and we write
\[
  \bgam_\bullet:\mcN_\pm\to\mcN_\pm^{\gamma_\bullet(\Gamma_\bullet)}
\]
for the homomorphisms of groups integrating them.
So $\bgam_\bullet=\bgam_\bullet\circ\pi_{\Gamma_\bullet}$, $\bgam_\bullet(\exp({z} E_{\alpha}))=\exp({z} E_{\beta})$ if~$\beta=\gamma_\bullet(\alpha)$, $\bgam_\bullet(n^T)=\bgam_\bullet(n)^T$, and $\bgam_\bullet^m$ is trivial for $m$ large.
Set $C_{\gamma_\bullet}:=\frac12+\sum_{m\ge1}\gamma_\bullet^m$ on $\mfn_+\oplus\mfn_-$, and
\[
  \mfh_{\gamma_\bullet}:=\{\xi\in\mfh\mid\alpha(\xi)=\gamma_\bullet(\alpha)(\xi)\ \forall\alpha\in\Gamma_\bullet\},
  \qquad
  \mcH_{\gamma_\bullet}:=\{y\in\mcH\mid y^\alpha=y^{\gamma_\bullet(\alpha)}\ \forall\alpha\in\Gamma_\bullet\}^{\circ},
\]
where $\circ$ denotes the identity component; thus $\mcH_{\gamma_\bullet}=\exp\mfh_{\gamma_\bullet}$ is a torus and $\dim\mfh_{\gamma_\bullet}=|\Gamma|-|\Gamma_\bullet|$.
We write $\xi\wedge\eta:=\xi\otimes\eta-\eta\otimes\xi$, and $(\lambda\otimes\lambda')(\Psi)$ for the full contraction of $\Psi\in\mfh\otimes\mfh$ with $\lambda,\lambda'\in\mfh^*$.
Let~$\mcS(\gamma_\bullet)\subseteq\mfh\wedge\mfh$ be the set of the $s_\bullet$ such that
\begin{equation}
  \label{eq: system s}
  \big((\alpha-\gamma_\bullet(\alpha))\otimes\lambda\big)(s_\bullet)=\tfrac12\Kil{\alpha+\gamma_\bullet(\alpha)}{\lambda}
  \qquad\forall\alpha\in\Gamma_\bullet,\ \lambda\in\mfh^*.
\end{equation}
It is a non-empty affine space over $\mfh_{\gamma_\bullet}\wedge\mfh_{\gamma_\bullet}$ \cite[Chapter~6, \S5]{BD98}, and for $s_\bullet\in\mcS(\gamma_\bullet)$
\begin{equation}
  \label{eq: r}
  r_{\gamma_\bullet,s_\bullet}:=\tfrac12\Cas+s_\bullet+(1\otimes C_{\gamma_\bullet})\Cas_{-+}-(C_{\gamma_\bullet}\otimes1)\Cas_{+-}
\end{equation}
is a classical $R$-matrix in the Belavin--Drinfeld class of $\gamma_\bullet$ \cite[Theorem~6.1(1)]{BD98}.

A \newword{BD pair} is a pair $\gamma=(\gamma_{\rr},\gamma_{\cc})$ of BD maps $\gamma_{\rr}:\Gamma_{\rr}\to\Gamma$, $\gamma_{\cc}:\Gamma_{\cc}\to\Gamma$.
We set $\mfh_\gamma:=\mfh_{\gamma_{\rr}}\oplus\mfh_{\gamma_{\cc}}$ and~$\mcH_\gamma:=\mcH_{\gamma_{\rr}}\times\mcH_{\gamma_{\cc}}$, acting on $\mcG$ by $(y_{\rr},y_{\cc})\cdot U=y_{\rr}Uy_{\cc}$.
Let $\mcS(\gamma):=\mcS(\gamma_{\rr})\times\mcS(\gamma_{\cc})$, for $s=(s_{\rr},s_{\cc})\in\mcS(\gamma)$, let $r_\rr:=r_{\gamma_{\rr},s_{\rr}}$, let $r_\cc$ be the image of $r_{\gamma_{\cc},s_{\cc}}$ under $\xi\otimes\eta\mapsto\eta^T\otimes\xi^T$, and define
\begin{equation}
  \label{eq: bracket}
  \{f,g\}_{\gamma,s}:=r_\cc(f,g)^\cc-r_\rr(f,g)^\rr.
\end{equation}
Our conventions differ from those of \cite{gekhtman2023unifiedapproachexoticcluster}: in their notation, $\gamma_{\rr}=\gamma^\rr$ and $\gamma_{\cc}=(\gamma^\cc)^{-1}$, and \eqref{eq: bracket} is the Poisson bracket of \cite[Section~2.2]{gekhtman2023unifiedapproachexoticcluster} for the pair $(r_\rr,r_\cc)$; see \cite[Section~2.3]{ES}.
We write $(\mcG,\{\cdot,\cdot\}_{\gamma,s})$ for the Poisson variety $\mcG$ with this bracket.
Let $\gamma^T:=(\gamma_{\cc},\gamma_{\rr})$ and $s^T:=(s_{\cc},s_{\rr})$; the transpose $U\mapsto U^T$ is a Poisson isomorphism from $(\mcG,\{\cdot,\cdot\}_{\gamma,s})$ to $(\mcG,\{\cdot,\cdot\}_{\gamma^T,s^T})$ \cite[(2.11)]{SZ}.

The \newword{standard} pair is $(0,0)$.
As $\mcS((0,0))=(\mfh\wedge\mfh)^2$ contains $\mcS(\gamma)$ for every BD pair~$\gamma$, for $s\in\mcS(\gamma)$ we can compare $\{\cdot,\cdot\}_{\gamma,s}$ with the standard bracket $\{\cdot,\cdot\}_{(0,0),s}$; see \cref{thm: birational}.

\emph{Arrows.}
An \newword{arrow} of a BD map $\gamma_\bullet$ is a pair $\alpha\to\beta$ with $\alpha\in\Gamma_\bullet$ and $\beta=\gamma_\bullet(\alpha)$.
The \newword{row arrows} and the \newword{column arrows} of $\gamma$ are the arrows of $\gamma_{\rr}$ and of $\gamma_{\cc}$ respectively; this designation is part of the data of an arrow.
There are $|\Gamma_{\rr}|+|\Gamma_{\cc}|$ arrows in $\gamma$.
We write $a:\alpha\to\beta$ for an arrow with source $\alpha$ and target $\beta$.
In \cite{SZ}, where simple roots are labeled by integers, $\alpha$ and $\beta$ are labeled by the indices $i(a)$ and $j(a)$.
The source $\alpha$, with the same designation, is the row or column root corresponding to $a$ in \cite{ES}.
The arrows of $\gamma^T$ are those of $\gamma$ with the opposite designation.
A BD map is determined by its graph, so $\gamma$ is determined by its arrows, and we identify it with the set of its arrows when convenient: for an arrow $a$, $\gamma\setminus\{a\}$ is the pair whose arrows are those of $\gamma$ other than $a$, and $(\{a\},0)$ and $(0,\{a\})$ are the pairs whose only arrow is $a$, as a row arrow and as a column arrow respectively.

\emph{Aperiodic pairs.}
Following \cite[Definition~2.2]{ES} (cf.\ \cite[Section~3.1]{2019arXiv190202902G} and \cite[Section~4.1]{gekhtman2023unifiedapproachexoticcluster} in type~A), the \newword{alternating map} of a BD pair $\gamma$ is the partial injective map on the set of its arrows which sends an arrow $a:\alpha\to\beta$ to the arrow of the opposite designation with source $\beta^*$, whenever such an arrow exists.
An arrow of $\gamma$ is \newword{initial} if it is not in the image of the alternating map.
So a row arrow~$a:\alpha\to\beta$ is initial if and only if~$\alpha^*\notin\gamma_{\cc}(\Gamma_{\cc})$, and a column arrow is initial if and only if $\alpha^*\notin\gamma_{\rr}(\Gamma_{\rr})$.

\begin{definition}
  \label{def: aperiodic}
  A BD pair $\gamma$ is \newword{aperiodic} if its alternating map has no periodic points.
\end{definition}

\begin{lemma}
  \label{lem: initial}
  Let $\gamma$ be an aperiodic BD pair and $a$ an arrow of $\gamma$.
  Then $\gamma\setminus\{a\}$ is an aperiodic BD pair, with $\mcS(\gamma)\subseteq\mcS(\gamma\setminus\{a\})$ and $\mcH_\gamma\subseteq\mcH_{\gamma\setminus\{a\}}$.
  If $\gamma\neq(0,0)$, then $\gamma$ has an initial arrow.
\end{lemma}
\begin{proof}
  A restriction of a BD map is a BD map, and the alternating map of $\gamma\setminus\{a\}$ is a restriction of that of $\gamma$.
  The conditions defining $\mcS$ and $\mcH$ for $\gamma\setminus\{a\}$ are among those for $\gamma$.
  If no arrow were initial, the alternating map would be a bijection of the finite non-empty set of arrows, and all its points would be periodic.
\end{proof}

\section{The map \texorpdfstring{$h_\gamma$}{h}}
\label{sec: h}
In this section we write the map $h_\gamma$ of \cite{gekhtman2023unifiedapproachexoticcluster} in Bruhat coordinates, and prove \cref{thm: h}.

\subsection{Bruhat coordinates}
\label{sec: Bruhat}
Consider the open dense subset $\mcO:=\mcB_+\overline{w_0}\mcB_+$ of $\mcG$, the open cell of its Bruhat decomposition; multiplication gives an isomorphism of varieties $\mcN_+\times\mcB_+\to\mcO$, $(n,b)\mapsto n\overline{w_0}b$ \cite[Lemma~8.3.6(ii) and Corollary~8.3.11]{Spr98}.
Let $\nu_\rr$ be the projection on the first factor, so that for~$U\in\mcO$, $U\in \nu_\rr(U)\,\overline{w_0}\,\mcB_+$, and $\nu_\rr(nU)=n\,\nu_\rr(U)$ for $n\in\mcN_+$.
As~$\overline{w_0}\,v_{\varpi_{\alpha}}=v_{w_0\varpi_{\alpha}}$ is a lowest weight vector of $V(\varpi_{\alpha})$ we get, for every ${\alpha}\in\Gamma$ and every $U\in\mcO$,
\begin{equation}
  \label{eq: flags}
  Uv_{\varpi_{\alpha}}=\Delta_{w_0\varpi_{\alpha},\varpi_{\alpha}}(U)\;\nu_\rr(U)v_{w_0\varpi_{\alpha}}.
\end{equation}

Transposition maps $\mcO$ onto $\mcO^T=\mcB_-\overline{w_0}^{\,-1}\mcB_-$ which is isomorphic to $\mcB_-\times\mcN_-$.
Writing $\nu_\cc$ for the projection on the second factor we get $\nu_\cc(U)=\nu_\rr(U^T)^T$ for any $U\in\mcO^T$,  so that $U\in\mcB_-\,\overline{w_0}^{\,-1}\nu_\cc(U)$, and $\nu_\cc(Un)=\nu_\cc(U)\,n$ for $n\in\mcN_-$.
As $\Delta_{w_0\varpi_{\alpha},\varpi_{\alpha}}(U^T)=\Delta_{\varpi_{\alpha},w_0\varpi_{\alpha}}(U)$, \eqref{eq: flags} for $U^T$ reads
\begin{equation}
  \label{eq: flags T}
  U^Tv_{\varpi_{\alpha}}=\Delta_{\varpi_{\alpha},w_0\varpi_{\alpha}}(U)\;\nu_\cc(U)^Tv_{w_0\varpi_{\alpha}}.
\end{equation}
We refer to $\nu_\rr$ and~$\nu_\cc$ as \newword{Bruhat coordinates}; they enter the row and the column factor of $h_\gamma$ respectively, whence the indices.

Let $\gamma$ be a BD pair of $\mcG$.
We rewrite the map $h_\gamma$ of \cite[Section~3.1]{gekhtman2023unifiedapproachexoticcluster} as the rational map~$h_\gamma:\mcG\dashrightarrow\mcG$, defined on $\mcO\cap\mcO^T$ by
\begin{equation}
  \label{eq: h}
  \begin{gathered}
    h_\gamma(U)=H_{\rr}(U)\,U\,H_{\cc}(U),\\
    H_{\rr}(U)=\cdots\bgam_{\rr}^2(\nu_\rr(U))\,\bgam_{\rr}(\nu_\rr(U)),
    \qquad
    H_{\cc}(U)=\bgam_{\cc}(\nu_\cc(U))\,\bgam_{\cc}^2(\nu_\cc(U))\cdots;
  \end{gathered}
\end{equation}
the products are finite, as $\bgam_\bullet^m$ is trivial for $m$ large.
By the definition of~$\nu_\cc$, and as $\bgam_\bullet(n^T)=\bgam_\bullet(n)^T$, the factor $H_{\cc}(U)$ is the transpose of the factor $H_{\rr}(U^T)$ of the pair $\gamma^T$, and therefore
\begin{equation}
  \label{eq: h transpose}
  h_{\gamma}(U)=h_{\gamma^T}(U^T)^T.
\end{equation}
Moreover, as $H_{\rr}(U)\in\mcN_+$ and $\nu_\rr$ is equivariant for left multiplication by~$\mcN_+$,
\begin{equation}
  \label{eq: p of h}
  \nu_\rr\big(H_{\rr}(U)U\big)=\cdots\bgam_{\rr}^2(\nu_\rr(U))\,\bgam_{\rr}(\nu_\rr(U))\,\nu_\rr(U)=H_{\rr}(U)\,\nu_\rr(U).
\end{equation}

\begin{lemma}
  \label{lem: Bruhat form}
  The map $h_\gamma$ is the map of \cite[Section~3.1]{gekhtman2023unifiedapproachexoticcluster}.
\end{lemma}
\begin{proof}
  We compare to the form of the map given in \cite[Section~2.4]{ES}, which is in our conventions.
  Put~$w_{\rr}=w_0^{\Gamma_{\rr}}w_0$ and $w_{\cc}=w_0^{\Gamma_{\cc}}w_0$.
  A generic $U\in\mcG$ admits factorizations
  \begin{equation*}
    U=V_{\rr}M_{\rr}\enspace\text{with}\enspace V_{\rr}\in\mcN_-^{\Gamma_{\rr}},\ M_{\rr}\in\mcB_+\overline{w_{\rr}}\mcB_+
    \qquad\text{and}\qquad
    U=M_{\cc}V_{\cc}\enspace\text{with}\enspace V_{\cc}\in\mcN_+^{\Gamma_{\cc}},\ M_{\cc}\in\mcB_-\overline{w_{\cc}}^{\,-1}\mcB_-,
  \end{equation*}
  which determine $V_{\rr}$ and $V_{\cc}$.
  Let $\overline{V}_{\rr}\in\mcN_+^{\Gamma_{\rr}}$ and $\overline{V}_{\cc}\in\mcN_-^{\Gamma_{\cc}}$ be the elements such that
  \[
    V_{\rr}\overline{w_0^{\Gamma_{\rr}}}\in\overline{V}_{\rr}\,\mcB_-
    \qquad\text{and}\qquad
    \overline{w_0^{\Gamma_{\cc}}}V_{\cc}\in\mcB_+\overline{V}_{\cc}.
  \]

  We first show that $\overline{V}_{\rr}=\pi_{\Gamma_{\rr}}(\nu_\rr(U))$ and $\overline{V}_{\cc}=\pi_{\Gamma_{\cc}}(\nu_\cc(U))$.
  Let $K:=\Gamma_{\rr}$, so that $\mcB_+=\mcB_+^K\mcN(\Gamma\setminus K)$, and $\mcG^K$ normalizes $\mcN(\Gamma\setminus K)$.
  In $\mcG^K$ write $V_{\rr}\overline{w_0^K}=\overline{V}_{\rr}b_-$ with $b_-\in\mcB_-^K$, and write $M_{\rr}=b\,n\,\overline{w_{\rr}}\,b'$ with $b\in\mcB_+^K$, $n\in\mcN(\Gamma\setminus K)$ and $b'\in\mcB_+$.
  Since $\overline{w_0^K}^{\,-1}\mcB_+^K\overline{w_0^K}=\mcB_-^K$, we get $b_-\overline{w_0^K}^{\,-1}b=b'_-\overline{w_0^K}^{\,-1}$ with~$b'_-\in\mcB_-^K$, hence
  \[
    U=\overline{V}_{\rr}\,b_-\overline{w_0^K}^{\,-1}\,b\,n\,\overline{w_{\rr}}\,b'
    =\overline{V}_{\rr}\,n'\,b'_-\,\overline{w_0^K}^{\,-1}\overline{w_{\rr}}\,b'
  \]
  for some $n'\in\mcN(\Gamma\setminus K)$.
  As $\len(w_0)=\len(w_0^K)+\len(w_{\rr})$, we have $\overline{w_0}=\overline{w_0^K}\,\overline{w_{\rr}}$, and $\overline{w_0^K}^{\,2}\in\mcH$; so~$\overline{w_0^K}^{\,-1}\overline{w_{\rr}}\in\mcH\overline{w_0}$, and $b'_-\overline{w_0^K}^{\,-1}\overline{w_{\rr}}\in\overline{w_0}\mcB_+$.
  Therefore $U\in\overline{V}_{\rr}n'\overline{w_0}\mcB_+$, so $\pi_K(\nu_\rr(U))=\pi_K(\overline{V}_{\rr}n')=\overline{V}_{\rr}$.
  The claim on $\overline{V}_{\cc}$ follows by transposition, as $\overline{w}^{\,T}=\overline{w}^{\,-1}\in\overline{w}\,\mcH$ for the involution~$w=w_0^{\Gamma_{\cc}}$.

  By \cite[(2.5)]{ES}, the map of \cite[Section~3.1]{gekhtman2023unifiedapproachexoticcluster} is given by the formulas \eqref{eq: h} with $\overline{V}_{\rr}$ and $\overline{V}_{\cc}$ in place of $\nu_\rr(U)$ and $\nu_\cc(U)$; as $\bgam_\bullet\circ\pi_{\Gamma_\bullet}=\bgam_\bullet$, it coincides with $h_\gamma$.
\end{proof}

By \cref{lem: Bruhat form} and \cite[Theorem~3.1]{gekhtman2023unifiedapproachexoticcluster}, for every $s\in\mcS(\gamma)$ the map $h_\gamma$ is Poisson from $(\mcG,\{\cdot,\cdot\}_{(0,0),s})$ to $(\mcG,\{\cdot,\cdot\}_{\gamma,s})$, i.e.
\begin{equation}
  \label{eq: h Poisson}
  \{f\circ h_\gamma,g\circ h_\gamma\}_{(0,0),s}=\{f,g\}_{\gamma,s}\circ h_\gamma\qquad\text{for all }f,g\in\bbC[\mcG].
\end{equation}
The theorem is stated there for every simple $\mcG$ and every pair of BD triples, for $R$-matrices of $(0,0)$ and of $\gamma$ with the same Cartan parts (with the conventions of \cref{sec: BD}, these are $\frac12\Cas_0+s_{\rr}$ and $\frac12\Cas_0-s_{\cc}$).

For an arrow $a:\alpha\to\beta$ of a BD pair let
\[
  \Delta_a:=\Delta_{w_0\varpi_{{\alpha}^*},\varpi_{{\alpha}^*}}\ \text{ if $a$ is a row arrow},
  \qquad
  \Delta_a:=\Delta_{\varpi_{{\alpha}^*},w_0\varpi_{{\alpha}^*}}\ \text{ if $a$ is a column arrow},
\]
and $\mcG_a:=\{U\in\mcG\mid\Delta_a(U)\neq0\}$.

\begin{lemma}
  \label{prop: h properties}
  Let $\gamma$ be a BD pair of $\mcG$.
  \begin{enumerate}[(a)]
    \item\label{prop: h properties a} For $(y_{\rr},y_{\cc})\in\mcH_\gamma$, $h_\gamma(y_{\rr}Uy_{\cc})=y_{\rr}\,h_\gamma(U)\,y_{\cc}$.
    \item\label{prop: h properties b} If $\lambda^\rr(\beta^\vee)\le0$ for $\beta\in\gamma_{\rr}(\Gamma_{\rr})$ and $\lambda^\cc(\beta^\vee)\le0$ for $\beta\in\gamma_{\cc}(\Gamma_{\cc})$, then $\Delta_{\lambda^\rr,\lambda^\cc}$ is invariant under left multiplication by $\mcN_+^{\gamma_{\rr}(\Gamma_{\rr})}$ and under right multiplication by $\mcN_-^{\gamma_{\cc}(\Gamma_{\cc})}$, hence under~$h_\gamma$.
    In particular this applies to~$\Delta_a$ for every initial arrow~$a$.
  \end{enumerate}
\end{lemma}
\begin{proof}
  (a)
  Let $(y_{\rr},y_{\cc})\in\mcH_\gamma$.
  If $U\in n\,\overline{w_0}\mcB_+$, then $y_{\rr}Uy_{\cc}\in(y_{\rr}ny_{\rr}^{-1})\,\overline{w_0}\mcB_+$, as $\overline{w_0}$ normalizes $\mcH$; so~$\nu_\rr(y_{\rr}Uy_{\cc})=y_{\rr}\nu_\rr(U)y_{\rr}^{-1}$, and by transposition $\nu_\cc(y_{\rr}Uy_{\cc})=y_{\cc}^{-1}\nu_\cc(U)y_{\cc}$.
  Conjugation by an element of~$\mcH$ commutes with $\pi_{\Gamma_\bullet}$.
  For $y\in\mcH_{\gamma_\bullet}$, conjugation by~$y$ also commutes with $\bgam_\bullet$ on $\mcN_\pm^{\Gamma_\bullet}$: on the generators, $y\exp({z} E_{\alpha})y^{-1}=\exp(y^{\alpha}{z} E_{\alpha})$ is sent to $\exp(y^{\alpha}{z} E_{\beta})=y\exp({z} E_{\beta})y^{-1}$ for every arrow~$\alpha\to\beta$ of $\gamma_\bullet$, because $y^{\alpha}=y^{\beta}$, and similarly for the $F_{\alpha}$.
  Hence, by \eqref{eq: h},
  \[
    H_{\rr}(y_{\rr}Uy_{\cc})=y_{\rr}H_{\rr}(U)y_{\rr}^{-1},\qquad H_{\cc}(y_{\rr}Uy_{\cc})=y_{\cc}^{-1}H_{\cc}(U)y_{\cc},
  \]
  which gives the claim.

  (b)
  For $n\in\mcN_+^{\gamma_{\rr}(\Gamma_{\rr})}$ and $n'\in\mcN_-^{\gamma_{\cc}(\Gamma_{\cc})}$ we have $\Delta_{\lambda^\rr,\lambda^\cc}(nUn')=(n^Tv_{\lambda^\rr},Un'v_{\lambda^\cc})$.
  The group $\mcN_-^{\gamma_{\rr}(\Gamma_{\rr})}$ is generated by $\exp(zF_\beta)$ with~$\beta\in\gamma_{\rr}(\Gamma_{\rr})$, which fix $v_{\lambda^\rr}$ as $\lambda^\rr(\beta^\vee)\le0$; so $n^T$ fixes $v_{\lambda^\rr}$, and in the same way $n'$ fixes $v_{\lambda^\cc}$.
  This gives the first two claims, and the third follows by \eqref{eq: h}, as $H_{\rr}(U)\in\mcN_+^{\gamma_{\rr}(\Gamma_{\rr})}$ and~${H_{\cc}(U)\in\mcN_-^{\gamma_{\cc}(\Gamma_{\cc})}}$.
  For an initial row arrow $a$ with source $\alpha$, the weights of~$\Delta_a$ are $-\varpi_\alpha$, which pairs non-positively with every simple coroot, and~$\varpi_{\alpha^*}$, which pairs non-positively with~$\beta^\vee$ for $\beta\in\gamma_{\cc}(\Gamma_{\cc})$, as~$\alpha^*\notin\gamma_{\cc}(\Gamma_{\cc})$.
  Column arrows are similar.
\end{proof}

\subsection{Unipotent elements from vectors}
We recover elements of the subgroups~$\mcN(J)$ of \cref{sec: Lie} from vectors in fundamental representations.

\begin{lemma}[{cf.\ \cite[Section~2.4]{GLS08}}]
  \label{lem: vectors}
  Let $J\subseteq\Gamma$.
  There is a polynomial map $P_J:\prod_{\alpha\in J}V(\varpi_{\alpha^*})\to\mcN(J)$ such that $P_J\big((nv_{w_0\varpi_{\alpha^*}})_{\alpha\in J}\big)=n$ for every $n\in\mcN(J)$.
\end{lemma}
\begin{proof}
  Fix root vectors $e_\theta$ and an order on the positive roots $\theta$ whose support meets~$J$.
  Applied to the solvable group $\mcH\mcN(J)$, \cite[Lemma~8.2.2]{Spr98} shows that the map $(z_{\theta})_{\theta}\mapsto\prod_{\theta}\exp(z_{\theta} e_{\theta})$, with $\theta$ running over these roots, is an isomorphism of varieties from an affine space to $\mcN(J)$.
  We show by induction on the height of $\theta$ that $z_{\theta}$ is a polynomial in the coordinates of the vectors $nv_{w_0\varpi_{{\alpha}^*}}$ for $\alpha\in J$, where~$n=\prod_{\theta}\exp(z_{\theta} e_{\theta})$.
  Let $\theta$ be one of these roots, choose $\alpha\in J$ in its support, and put $v:=v_{w_0\varpi_{{\alpha}^*}}$, a lowest weight vector of weight $-\varpi_{\alpha}$.
  The component of $nv$ of weight $-\varpi_{\alpha}+\theta$ is $z_{\theta}\,e_{\theta} v$ plus a linear combination of vectors~$z_{\theta_1}\cdots z_{\theta_m}\,e_{\theta_1}\cdots e_{\theta_m}v$ with $m\ge2$ and $\theta_1+\dots+\theta_m=\theta$, so that each~$\theta_i$ has smaller height than~$\theta$.
  Finally~$e_\theta v\neq0$, as the~$\theta$-string through the lowest weight $-\varpi_\alpha$ of~$V(\varpi_{\alpha^*})$ has length $\varpi_\alpha(\theta^\vee)>0$, since $\alpha$ is in the support of~$\theta$.
  So $z_{\theta}$ is the value of a linear form on this component, minus a polynomial in the $z_{\theta_i}$.
\end{proof}

We will use two cases.
For $J=\Gamma$, \eqref{eq: flags T} and \cref{lem: vectors} express $\nu_\cc(U)^T$ as a polynomial in the vectors~$U^Tv_{\varpi_{\alpha}}/\Delta_{\varpi_{\alpha},w_0\varpi_{\alpha}}(U)$:
\begin{equation}
  \label{eq: q from vectors}
  \nu_\cc(U)^T=P_{\Gamma}\Big(\big(\Delta_{\varpi_{{\alpha}^*},w_0\varpi_{{\alpha}^*}}(U)^{-1}\,U^Tv_{\varpi_{{\alpha}^*}}\big)_{{\alpha}\in\Gamma}\Big).
\end{equation}
For $J=\{\alpha\}$, let $a:\alpha\to\beta$ be a row arrow of a BD pair $\gamma$ and $K:=\Gamma\setminus\{\alpha\}$.
For $U\in\mcO$, the element~$\nu_\rr(U)\,\pi_K(\nu_\rr(U))^{-1}$ lies in $\mcN(\{\alpha\})$.
The vector $v_{w_0\varpi_{{\alpha}^*}}=v_{-\varpi_{\alpha}}$ is fixed by $\mcN_+^K$, so \eqref{eq: flags} gives~$Uv_{\varpi_{{\alpha}^*}}=\Delta_a(U)\,\nu_\rr(U)\,\pi_K(\nu_\rr(U))^{-1}v_{w_0\varpi_{{\alpha}^*}}$.
Hence the regular map
\begin{equation}
  \label{eq: r_a}
  \nu_a:\mcG_a\to\mcN(\{\alpha\}),
  \qquad
  \nu_a(U):=P_{\{\alpha\}}\big(\Delta_a(U)^{-1}\,Uv_{\varpi_{{\alpha}^*}}\big)
\end{equation}
satisfies
\begin{equation}
  \label{eq: r on O}
  \nu_a(U)=\nu_\rr(U)\,\pi_K\big(\nu_\rr(U)\big)^{-1}
  \qquad\text{for }U\in\mcO.
\end{equation}
It only depends on the line spanned by $Uv_{\varpi_{{\alpha}^*}}$; so, as in the proof of \cref{prop: h properties b},
\begin{equation}
  \label{eq: r invariance}
  \nu_a(Un_-)=\nu_a(U)
  \qquad\text{for }n_-\in\mcN_-^{\gamma_{\cc}(\Gamma_{\cc})},\text{ if $a$ is initial.}
\end{equation}
For a column arrow $a:\alpha\to\beta$ we define $\nu_a$ by transposition:
\begin{equation}
  \label{eq: r_a column}
  \nu_a(U):=P_{\{\alpha\}}\big(\Delta_a(U)^{-1}\,U^Tv_{\varpi_{{\alpha}^*}}\big)^T\in\mcN(\{\alpha\})^T,
\end{equation}
the transpose of the map \eqref{eq: r_a} for $a$ as an arrow of~$\gamma^T$, evaluated at $U^T$.

\subsection{\texorpdfstring{Factorizing $h_\gamma$}{Factorizing h}}
Let $\gamma$ be a BD pair, $a:\alpha\to\beta$ an initial arrow of $\gamma$, and $\delta:=\gamma\setminus\{a\}$.
For $\bullet$ the designation of~$a$, let $\bgam'_\bullet:=\bgam_\bullet\circ\pi_{\Gamma_\bullet\setminus\{\alpha\}}$ be the corresponding homomorphism for~$\delta$.
For~$U\in\mcG_a$ define, for a row arrow and for a column arrow respectively, the maps
\begin{equation}
  \label{eq: S_a}
  S_a(U):=\cdots\bgam_{\rr}^2\big(\nu_a(U)\big)\,\bgam_{\rr}\big(\nu_a(U)\big)\,U,
  \qquad
  S_a(U):=U\,\bgam_{\cc}\big(\nu_a(U)\big)\,\bgam_{\cc}^2\big(\nu_a(U)\big)\cdots.
\end{equation}

\begin{proposition}
  \label{prop: deletion}
  \leavevmode
  \begin{enumerate}[(a)]
    \item\label{prop: deletion a} $S_a$ is an automorphism of the variety $\mcG_a$, and $\Delta_a\circ S_a=\Delta_a$.
    Its inverse is, for a row arrow and for a column arrow respectively,
    \begin{equation}
      \label{eq: S inverse}
      \begin{gathered}
        S_a^{-1}(U)=\Big(\bgam_{\rr}\big(\nu_a(U)\big)\,\bgam'_{\rr}\Big(\bgam_{\rr}\big(\nu_a(U)\big)\Big)\,\bgam'^{\,2}_{\rr}\Big(\bgam_{\rr}\big(\nu_a(U)\big)\Big)\cdots\Big)^{-1}U,\\
        S_a^{-1}(U)=U\,\Big(\cdots\bgam'^{\,2}_{\cc}\Big(\bgam_{\cc}\big(\nu_a(U)\big)\Big)\,\bgam'_{\cc}\Big(\bgam_{\cc}\big(\nu_a(U)\big)\Big)\,\bgam_{\cc}\big(\nu_a(U)\big)\Big)^{-1},
      \end{gathered}
    \end{equation}
    \item\label{prop: deletion b} $h_\gamma=S_a\circ h_\delta$ as rational maps.
    \item\label{prop: deletion c} $S_a$ preserves the volume.
  \end{enumerate}
\end{proposition}

The proof uses the pairs $(\gamma_{\rr},0)$ with no column arrows; for them $h_{(\gamma_{\rr},0)}(U)=H_{\rr}(U)\,U$.

\begin{lemma}
  \label{lem: one-sided}
  Let $\gamma_{\rr}$ be a BD map.
  Then $h_{(\gamma_{\rr},0)}$ restricts to an automorphism of the variety $\mcO$, with inverse
  \begin{equation}
    \label{eq: one-sided inverse}
    h_{(\gamma_{\rr},0)}^{-1}(U)=\bgam_{\rr}\big(\nu_\rr(U)\big)^{-1}\,U,
  \end{equation}
  and it preserves the volume.
\end{lemma}
\begin{proof}
  In the coordinates $(n,b)\in\mcN_+\times\mcB_+$ of $\mcO$, \eqref{eq: p of h} shows that $h_{(\gamma_{\rr},0)}$ and the right hand side of \eqref{eq: one-sided inverse} are the maps $(n,b)\mapsto(\varphi(n),b)$ and $(n,b)\mapsto(\varphi'(n),b)$, where
  \[
    \varphi(n):=\cdots\bgam_{\rr}^2(n)\,\bgam_{\rr}(n)\,n,\qquad\varphi'(n):=\bgam_{\rr}(n)^{-1}n.
  \]
  As $\bgam_{\rr}$ is a homomorphism, $\bgam_{\rr}(\varphi(n))=\cdots\bgam_{\rr}^2(n)\,\bgam_{\rr}(n)$, so $\varphi'(\varphi(n))=n$.
  Also $\varphi(\varphi'(n))=n$, as the product $\cdots\bgam_{\rr}^2(\varphi'(n))\,\bgam_{\rr}(\varphi'(n))\,\varphi'(n)$ telescopes to~$n$.

  The pullback of the volume form $\omega$ to $\mcN_+\times\mcB_+$ is invariant under left translations of the first factor and right translations of the second one.
  These form a group acting simply transitively, so the pullback is a constant multiple of the product of a left invariant form on $\mcN_+$ and a right invariant form on $\mcB_+$.
  It remains to show that~$\varphi'$ preserves the left invariant volume form of $\mcN_+$.
  Let $\mfn_+=\bigoplus_{m\ge1}\mfn_m$ be the grading by the height of the roots.
  By the Baker--Campbell--Hausdorff formula, for $\xi,\eta\in\mfn_+$ the component of $\log(\exp(\eta)\exp(\xi))$ in $\mfn_m$ is $\xi_m+\eta_m$ plus a polynomial in the components of $\xi$ and $\eta$ of height smaller than $m$.
  Taking $\eta$ constant, left translations are triangular with unit diagonal in the linear coordinates of $\mfn_+$ ordered by height; so the left invariant form is, in these coordinates, the constant form.
  Taking $\eta=-\gamma_{\rr}(\xi)$, the map~$\log\circ\varphi'\circ\exp$ is block triangular with respect to the grading, with diagonal blocks the restrictions of $1-\gamma_{\rr}$ to the $\mfn_m$: indeed $\gamma_{\rr}$ preserves the height.
  These have determinant $1$, since $\gamma_{\rr}$ is nilpotent on~$\mfn_+$.
\end{proof}

\begin{proof}[Proof of \cref{prop: deletion}]
  We first let $a$ be a row arrow.

  \emph{(a) and (c).}
  These only involve $\gamma_{\rr}$ and $a$, and we prove them by comparison of the pairs $(\gamma_{\rr},0)$ and~$(\gamma'_{\rr},0)$, where $\gamma'_{\rr}$ is the row map of $\delta$, i.e.\ the restriction of $\gamma_{\rr}$ to $\Gamma_{\rr}\setminus\{\alpha\}$.
  By \cref{lem: one-sided}, $S:=h_{(\gamma_{\rr},0)}\circ h_{(\gamma'_{\rr},0)}^{-1}$ is an automorphism of $\mcO$ which preserves the volume, and both $h_{(\gamma_{\rr},0)}$ and $h_{(\gamma'_{\rr},0)}^{-1}$ multiply their argument on the left by an element of $\mcN_+$.
  Let $U\in\mcO$, and $S(U)=n\,U$ with $n\in\mcN_+$.
  By \eqref{eq: one-sided inverse} for $\gamma'_{\rr}$ and for $\gamma_{\rr}$, and since $\nu_\rr(n\,U)=n\,\nu_\rr(U)$,
  \[
    \bgam'_{\rr}\big(\nu_\rr(U)\big)^{-1}\,U=h_{(\gamma'_{\rr},0)}^{-1}(U)=h_{(\gamma_{\rr},0)}^{-1}(n\,U)=\bgam_{\rr}\big(n\,\nu_\rr(U)\big)^{-1}\,n\,U .
  \]
  Hence $n=\bgam_{\rr}(n)\,\bgam_{\rr}(\nu_\rr(U))\,\bgam'_{\rr}(\nu_\rr(U))^{-1}=\bgam_{\rr}(n)\,\bgam_{\rr}(\nu_a(U))$, by \eqref{eq: r on O} and as $\bgam_{\rr}=\bgam_{\rr}\circ\pi_{\Gamma_{\rr}}$.
  Substituting this identity into itself, and using that $\bgam_{\rr}^m$ is trivial for $m$ large, shows that $n$ is the left factor in the first formula of \eqref{eq: S_a}, i.e.\ $S=S_a$ on $\mcO$.
  Exchanging the roles of $\gamma_{\rr}$ and $\gamma'_{\rr}$ we get $S^{-1}(U)=\hat n\,U$ with~$\hat n=\bgam'_{\rr}(\hat n)\,\bgam'_{\rr}(\nu_\rr(U))\,\bgam_{\rr}(\nu_\rr(U))^{-1}=\bgam'_{\rr}(\hat n)\,\bgam_{\rr}(\nu_a(U))^{-1}$ by \eqref{eq: r on O}; substituting this identity into itself shows that $\hat n$ is the left factor in the first line of \eqref{eq: S inverse}, i.e.\ that line holds on $\mcO$.

  The map $S_a$ and the right hand side of the first line of \eqref{eq: S inverse} are regular on $\mcG_a$, as $\nu_a$ is, and they map $\mcG_a$ to itself preserving $\Delta_a$, by \cref{prop: h properties b}.
  They are inverse to each other on the dense subset $\mcO$ of $\mcG_a$, hence on $\mcG_a$; here $\mcO\subseteq\mcG_a$ by \eqref{eq: flags}, as $Uv_{\varpi_{{\alpha}^*}}\neq0$.
  This proves (a).
  As $S$ preserves the volume and~$S=S_a$ on $\mcO$, the regular form $\omega$ on $\mcG_a$ and the pullback of $\omega$ along $S_a$ agree on $\mcO$, hence on $\mcG_a$; this proves (c).

  \emph{(b).}
  As $S=S_a$ on $\mcO$ and $h_{(\gamma'_{\rr},0)}$ maps $\mcO$ to itself, $h_{(\gamma_{\rr},0)}=S\circ h_{(\gamma'_{\rr},0)}$ agrees with $S_a\circ h_{(\gamma'_{\rr},0)}$ on $\mcO$, and hence
  \begin{equation}
    \label{eq: one-sided deletion}
    h_{(\gamma_{\rr},0)}=S_a\circ h_{(\gamma'_{\rr},0)}
  \end{equation}
  as rational maps.
  As $H_{\cc}$ is the same for $\gamma$ and $\delta$ and takes values in~$\mcN_-^{\gamma_{\cc}(\Gamma_{\cc})}$, \eqref{eq: h}, \eqref{eq: r invariance} and \eqref{eq: one-sided deletion} give
  \[
    S_a\big(h_\delta(U)\big)=S_a\big(h_{(\gamma'_{\rr},0)}(U)\big)\,H_{\cc}(U)=h_{(\gamma_{\rr},0)}(U)\,H_{\cc}(U)=h_\gamma(U).
  \]

  This concludes the case of a row arrow; suppose now that $a$ is a column arrow.
  Then $a$ is an initial row arrow of $\gamma^T$, and the claims follow by transposition, using \eqref{eq: h transpose}, the definitions \eqref{eq: r_a column} and \eqref{eq: S_a}, and the fact that the pullback of $\omega$ along $U\mapsto U^T$ is $(-1)^{\dim\mfn_+}\omega$.
\end{proof}

By \cref{lem: initial}, the arrows of an aperiodic BD pair $\gamma$ with $n$ arrows can be ordered as $a_1,\dots,a_n$ so that $a_m$ is an initial arrow of the pair $\gamma^{(m)}$ with arrows $a_1,\dots,a_m$, for every $m\in[1,n]$.

\begin{theorem}
  \label{thm: birational}
  Let $\gamma$ be an aperiodic BD pair of $\mcG$ with $n$ arrows, and $a_1,\dots,a_n$ an ordering of its arrows as above.
  \begin{enumerate}[(a)]
    \item\label{thm: birational a} $h_\gamma=S_{a_n}\circ\dots\circ S_{a_1}$, where $S_{a_m}$ is the automorphism of $\mcG_{a_m}$ attached to $a_m$ as an initial arrow of $\gamma^{(m)}$.
    \item\label{thm: birational b} The map $h_\gamma$ is birational and preserves the volume.
    \item\label{thm: birational c} For every $s\in\mcS(\gamma)$, $h_\gamma$ is a birational Poisson map from $(\mcG,\{\cdot,\cdot\}_{(0,0),s})$ to $(\mcG,\{\cdot,\cdot\}_{\gamma,s})$, equivariant for $\mcH_\gamma$.
  \end{enumerate}
\end{theorem}
\begin{proof}
  (a) follows by induction on $n$ from \cref{lem: initial} and \cref{prop: deletion b}, as $h_{(0,0)}$ is the identity.
  Each $S_{a_m}$ is an automorphism of a dense open subset of $\mcG$ which preserves the volume, which gives (b).
  Then (c) is \cref{prop: h properties a} and \eqref{eq: h Poisson}: the identity \eqref{eq: h Poisson} extends to rational functions by the quotient rule, as $h_\gamma$ is dominant.
\end{proof}

\begin{remark}
  \label{rmk: inverse}
  By \cref{thm: birational a} and \cref{prop: deletion a}, $h_\gamma^{-1}=S_{a_1}^{-1}\circ\dots\circ S_{a_n}^{-1}$ is given by explicit formulas.
  For a simple pair $\gamma$ in the sense of \cite[Definition~3.1]{SZ} every arrow is initial, the maps $\bgam_\bullet^2$ are trivial, and each $S_a$ multiplies by an element of a single root subgroup; compare \cite[Lemma~3.5(d)]{SZ}.
\end{remark}

\section{Cluster structures from words}
\label{sec: seeds}
We recall the seeds of \cite{BFZ03} and the BD word seeds of \cite{ES}, following \cite[Sections~4 and~5]{SZ}, and show that the latter define a cluster structure on~$\mcG$ with the properties (i), (iii), (iv) and (v) (\cref{thm: structure}).
The main step is a description of the columns of their exchange matrices (\cref{prop: columns}).
In \cite{SZ} these constructions depend on a choice of side, source $\sigma$ or target $\tau$, for each arrow; whenever we refer to \cite{SZ}, it is with the source side, which gives the data of~\cite{ES}.

\subsection{Words and the seeds of Berenstein, Fomin and Zelevinsky}
\label{sec: words}
Let $\Gamma^+:=\{\zeta^+\mid\zeta\in\Gamma\}$ and~$\Gamma^-:=\{\zeta^-\mid\zeta\in\Gamma\}$ be two disjoint copies of~$\Gamma$, and $\Gamma^\pm:=\Gamma^+\sqcup\Gamma^-$.
For a sequence $\mathbf w$ of simple roots, $\mathbf w^+$ and $\mathbf w^-$ are the sequences obtained by replacing each $\zeta$ with $\zeta^+$ and $\zeta^-$ respectively.
A \newword{word} is a sequence $\bfi=(i_p)_{p\in[m,n]}$ of \newword{letters} in $\Gamma^\pm$, indexed by an interval $[m,n]$ of integers with $m\le n$, the \newword{positions}.
The \newword{level} of $\zeta^\pm$ is $|\zeta^\pm|:=\zeta$, and its sign is $\varepsilon(\zeta^\pm):=\pm1$: the letters in $\Gamma^+$ are \newword{positive} and those in~$\Gamma^-$ \newword{negative}.
The \newword{slots} of $\bfi$ are the integers $z$ such that $z$ or $z+1$ is a position.
The letter $i_p$ lies between the slots $p-1$ and $p$, and the first and the last slot are the \newword{end slots}.
For each ${\zeta}\in\Gamma$, the letters at level~${\zeta}$ cut the slots into intervals, the \newword{chambers} of $\bfi$ at level ${\zeta}$.
We write $c_{\zeta}(z)$ for the one at level ${\zeta}$ containing the slot $z$, and $C(\bfi)$ for the set of all chambers.\footnote{\cite{BFZ03} writes $\pm x$ for our $\zeta^\pm$ if $x$ labels~$\zeta$; \cite{ES} and \cite{SZ} moreover write $c_x(z)$ and $x^*$ for our $c_\zeta(z)$ and~$\zeta^*$.}
A chamber is \newword{$\bfi$-exchangeable} if it contains no end slot, and an \newword{end chamber} otherwise.
If $\zeta=|i_p|$, the letter $i_p$ separates $\lch_p:=c_\zeta(p-1)$ from~$\rch_p:=c_\zeta(p)$; we call them the \newword{chambers of the letter}.
For a slot $z$ let $u_{\le z}$ be the product of the~$s_{|i_p|}$ over the negative letters $i_p$ with $p\le z$, in increasing order of $p$, and $v_{>z}$ the product of the~$s_{|i_p|}$ over the positive letters $i_p$ with $p>z$, in decreasing order of $p$.
The \newword{row weight} and the \newword{column weight} of the chamber $k=c_{\zeta}(z)$ are $\lambda^\rr_k:=u_{\le z}\varpi_{\zeta}$ and $\lambda^\cc_k:=v_{>z}\varpi_{\zeta}$, which do not depend on $z\in k$.

For distinct ${\zeta},{\zeta'}\in\Gamma$, let $M_{\zeta\zeta'}$ be the set of positions of the letters at levels ${\zeta}$ and ${\zeta'}$, and for $p\in M_{\zeta\zeta'}$ put $\varphi_{\zeta\zeta'}(p):=\varepsilon(i_p)$ if $|i_p|={\zeta'}$ and $\varphi_{\zeta\zeta'}(p):=-\varepsilon(i_p)$ if $|i_p|={\zeta}$.
Let $\tB(\bfi)=(b_{k\ell})$ be the matrix with rows labeled by $C(\bfi)$ and columns by the $\bfi$-exchangeable chambers, where
\begin{equation}
  \label{eq: B entries}
  b_{k\ell}=
  \begin{cases}
    \varepsilon(i_p) & \text{if } (k,\ell)=(\lch_p,\rch_p),\\
    -\varepsilon(i_p) & \text{if } (k,\ell)=(\rch_p,\lch_p),\\
    -\frac12\zeta'(\zeta^\vee)\big(\varphi_{\zeta\zeta'}(p')-\varphi_{\zeta\zeta'}(p)\big) & \text{if } (k,\ell)=\big(c_{\zeta}(p),c_{\zeta'}(p)\big) \text{ with } p<p' \text{ consecutive in } M_{\zeta\zeta'},\\
    0 & \text{otherwise.}
  \end{cases}
\end{equation}

A \newword{double reduced word} is a reduced word $\bfi=(i_1,\dots,i_L)$ for $(w_0,w_0)$ in the sense of \cite[Section~2.2]{BFZ03}, i.e.\ a shuffle of $\mathbf w^-$ and $(\mathbf w')^+$ for two reduced words $\mathbf w,\mathbf w'$ for $w_0$.
So the slots are $[0,L]$ with~$L=2\len(w_0)$, and every level carries letters of both signs.
For a double reduced word, the \newword{minor} of $k$ is~$\Delta(k;\bfi):=\Delta_{\lambda^\rr_k,\lambda^\cc_k}$.
By \cite[Theorem~2.10]{BFZ03} and \cite[Proposition~3.1]{ES}, $\Sigma(\bfi):=\big((\Delta(k;\bfi))_{k\in C(\bfi)},\tB(\bfi)\big)$ is a seed in $\bbC(\mcG)$, with the end chambers frozen; in particular the $\Delta(k;\bfi)$ are algebraically independent and generate $\bbC(\mcG)$~\cite[Theorem~1.12 and its proof]{FZ99}.
The cluster structure defined by $\Sigma(\bfi)$ does not depend on $\bfi$ \cite[Corollary~3.16]{ES}: it is the \newword{standard} one, considered in \cite{BFZ03} on the open double Bruhat cell; by \cite[Theorem~B.1]{QY25} its upper cluster algebra is $\bbC[\mcG]$.

We regard vectors indexed by chambers as columns.
We write $\bone_\ell$ for the one which is $1$ at $\ell$ and~$0$ elsewhere, and $\bb_\ell$ for the column of $\tB(\bfi)$ at an $\bfi$-exchangeable chamber~$\ell$.
For such a vector~$\bm$ let~$\lambda^\bullet_\bm:=\sum_km_k\lambda^\bullet_k$.
As $u_{\le0}=v_{>L}=e$ and $u_{\le L}=v_{>0}=w_0$, the minors of the end chambers are
\begin{equation}
  \label{eq: BFZ frozen}
  \Delta(c_{\zeta}(0);\bfi)=\Delta_{\varpi_{\zeta},w_0\varpi_{\zeta}},
  \qquad
  \Delta(c_{\zeta}(L);\bfi)=\Delta_{w_0\varpi_{\zeta},\varpi_{\zeta}}.
\end{equation}
The exchange relations are bihomogeneous \cite[Lemma~4.22]{MR2683456}, \cite[(3.4)]{ES}: for every $\bfi$-exchangeable~$\ell$,
\begin{equation}
  \label{eq: homogeneity}
  \lambda^\rr_{\bb_\ell}=0,
  \qquad
  \lambda^\cc_{\bb_\ell}=0 .
\end{equation}
For $s\in(\mfh\wedge\mfh)^2$, the minors $\Delta(k;\bfi)$ are log-canonical for $\{\cdot,\cdot\}_{(0,0),s}$; we write $\stdOm(\bfi;s)$ for their coefficient matrix, which is given in \cite[Lemma~4.3]{SZ}.
By \cite[Proposition~4.6]{SZ}, for every $\bfi$-exchangeable chamber~$\ell$ at the level ${\zeta}$
\begin{equation}
  \label{eq: BFZ compatibility}
  \bb_\ell^T\,\stdOm(\bfi;s)=-\tfrac12\Kil{\zeta}{\zeta}\,\bone_\ell^T .
\end{equation}
For $s=0$, log-canonicity and \eqref{eq: BFZ compatibility} go back to \cite[Corollary~4.21 and Theorem~4.18]{MR2683456}, and compatibility for $s_{\cc}=-s_{\rr}$ to \cite[Theorem~5.1(iv)]{MR2978758}.

The \newword{root} of a negative letter $i_p$ is $u_{\le p-1}(|i_p|)$, and that of a positive letter $i_p$ is $v_{>p}(|i_p|)$.
In a double reduced word every simple root is the root of exactly one negative and exactly one positive letter.

\begin{lemma}[{cf.\ \cite[Lemma~3.11]{ES}}]
  \label{lem: sign}
  Let $\bfi$ be a double reduced word, $i_p$ a letter of~$\bfi$ with root~$\zeta$, and~$\bullet$ equal to~$\rr$ if $i_p$ is negative and to~$\cc$ if it is positive.
  Then $\varepsilon(i_p)\,\lambda^\bullet_k(\zeta^\vee)\le0$ for every chamber $k$ with a slot~$\le p-1$, and $\varepsilon(i_p)\,\lambda^\bullet_k(\zeta^\vee)\ge0$ for every chamber $k$ with a slot $\ge p$.
  Moreover $\lambda^\bullet_{\rch_p}-\lambda^\bullet_{\lch_p}=\varepsilon(i_p)\,\zeta$, with~$\varepsilon(i_p)\,\lambda^\bullet_{\rch_p}(\zeta^\vee)=1$, and the other weights of $\lch_p$ and~$\rch_p$ are equal.
\end{lemma}

For a positive letter this is \cite[Lemma~3.11]{ES}, except for the relations between the weights of~$\lch_p$ and~$\rch_p$.
These relations are immediate: for the positive letter $i_p$ with root~$\zeta$, $u_{\le p-1}=u_{\le p}$, and~${\lambda^\cc_{\lch_p}=v_{>p}s_{|i_p|}\varpi_{|i_p|}=\lambda^\cc_{\rch_p}-\zeta}$.
The case of a negative letter is proved in the same way.

\subsection{The BD word seeds}
\label{sec: BD word seeds}
From now on $\gamma$ is an aperiodic BD pair of $\mcG$; in this section we also fix a double reduced word $\bfi$.
To each arrow $a:\alpha\to\beta$ of $\gamma$ we attach the following data:
\[
  \begin{array}{l|ll}
    & \text{row arrow} & \text{column arrow}\\\hline
    \text{its \newword{thawed chamber} $t_a$} & c_{\alpha^*}(L) & c_{\alpha^*}(0)\\[2pt]
    \text{its \newword{inversion letter}, at the position $p_a$} & \text{negative, with root }\beta & \text{positive, with root }\beta\\[2pt]
    \text{its \newword{virtual letter}, to be added to $\bfi$} & (\alpha^*)^-\ \text{at the right end} & (\alpha^*)^+\ \text{at the left end}\\[2pt]
    \text{its \newword{exponents} $e_a(k)$ for $k\in C(\bfi)$} & [\lambda^\rr_k(\beta^\vee)]_+ & [\lambda^\cc_k(\beta^\vee)]_+
  \end{array}
\]
These are the data attached to the row or column root $\alpha$ in \cite[Definition~3.5]{ES}, and those of $a$ in \cite[Section~5.1]{SZ}.
We write $\be_a:=(e_a(k))_{k\in C(\bfi)}$.
By \eqref{eq: BFZ frozen}, $\Delta(t_a;\bfi)=\Delta_a$ and the thawed chambers of different arrows are different.
The \newword{dipole} of $a$ is the vector
\[
  \bd_a:=\varepsilon(i_{p_a})\big(\bone_{\rch_{p_a}}-\bone_{\lch_{p_a}}\big).
\]
We have $(\bd_a)_{t_a}=0$: for a row arrow, the row weights of the chambers of the inversion letter pair to $\pm1$ with $\beta^\vee$ (\cref{lem: sign}), while the row weight $-\varpi_{\alpha}$ of $t_a$ pairs to $0$, as ${\beta}\neq {\alpha}$; for a column arrow the same holds for the column weights.

\begin{definition}[{\cite[Definition~3.5]{ES}}]
  \label{def: BD word seed}
  The \newword{BD word seed} is $\Sigma_\gamma(\bfi):=\big(\bx_\gamma(\bfi),\tB_\gamma(\bfi)\big)$, where:
  \begin{enumerate}[(a)]
    \item\label{def: BD word seed a} \emph{Index set.}
    The index set is $\mcI:=C(\bfi)$, with $\mcI_\ex$ the set of thawed and $\bfi$-exchangeable chambers, and $\mcI_\fr:=\mcI\setminus \mcI_\ex$.
    \item\label{def: BD word seed b} \emph{Exchange matrix.}
    The extended word $\bfi^\gamma$ is obtained from $\bfi$ by adding the virtual letters of the column arrows at the positions~$\le0$ and those of the row arrows at the positions~$\ge L+1$, both in decreasing order of the positions $p_a$ of the corresponding inversion letters.
    We regard $C(\bfi)$ as a subset of $C(\bfi^\gamma)$, identifying $c_{\zeta}(z)$ of $\bfi$ with $c_{\zeta}(z)$ of $\bfi^\gamma$ for $z\in[0,L]$, and let $\tB(\bfi^\gamma)_\mcI$ be the submatrix of $\tB(\bfi^\gamma)$ with rows $\mcI$ and columns $\mcI_\ex$.
    Let $\dipMat_\gamma(\bfi)$ be the restriction to the columns $\mcI_\ex$ of $\sum_{a\in\gamma}\big(\bd_a\bone_{t_a}^T-\bone_{t_a}\bd_a^T\big)$; the exchange matrix is
    \[
      \tB_\gamma(\bfi):=\tB(\bfi^\gamma)_\mcI+\dipMat_\gamma(\bfi).
    \]
    We write $\bb^\gamma_k$ for the column of $\tB_\gamma(\bfi)$ at $k\in\mcI_\ex$.
    \item\label{def: BD word seed c} \emph{Cluster.}
    For $k\in\mcI$ define recursively
    \begin{equation}
      \label{eq: Phi}
      \Phi_\gamma(k;\bfi):=\Delta(k;\bfi)\prod_{a\in\gamma}\Phi_\gamma(t_a;\bfi)^{e_a(k)}.
    \end{equation}
    Let $x_\gamma(k;\bfi):=\Phi_\gamma(k;\bfi)\circ h_\gamma^{-1}$; the cluster is~${\bx_\gamma(\bfi):=(x_\gamma(k;\bfi))_{k\in \mcI}}$.
  \end{enumerate}
\end{definition}

\begin{lemma}[{\cite[Lemma~3.6]{ES}}]
  \label{lem: thawed exponents}
  For arrows $a,b$ of $\gamma$, the exponent $e_a(t_b)$ is $1$ if the alternating map sends~$a$~to~$b$, and $0$ otherwise.
\end{lemma}

So the recursion \eqref{eq: Phi} terminates, as $\gamma$ is aperiodic, and the functions~$x_\gamma(k;\bfi)$ are defined, as $h_\gamma$ is birational by \cref{thm: birational}.
The pair $\big((\Phi_\gamma(k;\bfi))_{k\in \mcI},\tB_\gamma(\bfi)\big)$ is a seed in $\bbC(\mcG)$ \cite[Section~3.3]{ES}, hence so is $\Sigma_\gamma(\bfi)$, as $h_\gamma$ is birational.

Let $N_\gamma$ be the matrix with rows and columns indexed by $\mcI$ whose column at $t_a$ is $\be_a$, for every arrow~$a$, and whose other columns vanish.
By \cref{lem: thawed exponents}, the column of $N_\gamma^{m+1}$ at $t_a$ is $\be_b$ if the $m$-th power of the alternating map sends $a$ to $b$, and vanishes otherwise.
$N_\gamma$ is nilpotent, as $\gamma$ is aperiodic, and
\begin{equation}
  \label{eq: Q}
  \expM_\gamma:=(1-N_\gamma)^{-1}=\sum_{m\ge0}N_\gamma^m
\end{equation}
is an integer matrix with determinant $1$ and non-negative entries.
For a simple pair $N_\gamma^2=0$, and $\expM_\gamma$ is the matrix $\expM_\sigma(\bfi)$ of \cite[Section~5.1]{SZ}.
Written for the exponents, the recursion \eqref{eq: Phi} reads $\expM=1+N_\gamma\expM$, whose unique solution is $\expM_\gamma$; so the rows of $\expM_\gamma$ are the exponents of the monomials $\Phi_\gamma(k;\bfi)$:
\begin{equation}
  \label{eq: Phi Q}
  \Phi_\gamma(k;\bfi)=\prod_{\ell\in\mcI}\Delta(\ell;\bfi)^{(\expM_\gamma)_{k\ell}} .
\end{equation}
As $\expM_\gamma^{-1}=1-N_\gamma$, for every vector $\bm$ indexed by $\mcI$
\begin{equation}
  \label{eq: Q inverse}
  \expM_\gamma^{-T}\bm=\bm-\textstyle\sum_{a\in\gamma}(\be_a^T\bm)\,\bone_{t_a},
  \qquad
  \expM_\gamma\bone_\ell=\bone_\ell\ \text{ if $\ell$ is not thawed},
  \qquad
  \expM_\gamma(\bone_{t_a}-\be_a)=\bone_{t_a}.
\end{equation}

For a word $\bfi=(i_p)_{p\in[m,n]}$ let $\bfi^T$ be the word, with the same positions, whose letter at~$p$ is $i_{m+n-p}$ with the opposite sign.
The slot~$z$ of~$\bfi$ corresponds to the slot $m+n-1-z$ of~$\bfi^T$, and this gives a bijection~$k\mapsto k^T$ from $C(\bfi)$ to $C(\bfi^T)$ which preserves levels and exchangeability.

\begin{lemma}[{\cite[Lemma~3.9]{ES}}]
  \label{lem: transpose}
  \leavevmode
  \begin{enumerate}[(a)]
    \item\label{lem: transpose a} For every word $\bfi$, $\tB(\bfi^T)$ is obtained from $\tB(\bfi)$ by relabeling rows and columns along $k\mapsto k^T$.
    \item\label{lem: transpose b} For a double reduced word $\bfi$, under these correspondences the inversion letters, thawed chambers and exponents of the row arrows of $\gamma$ in $\bfi$ become those of the column arrows of $\gamma^T$ in $\bfi^T$, and conversely.
    Also~${(\bfi^\gamma)^T=(\bfi^T)^{\gamma^T}}$ up to translation.
    The matrix~$\tB_{\gamma^T}(\bfi^T)$ is obtained from~$\tB_\gamma(\bfi)$ by relabeling rows and columns along $k\mapsto k^T$, and~${\Phi_{\gamma^T}(k^T;\bfi^T)=\Phi_\gamma(k;\bfi)^T}$ for every~$k\in C(\bfi)$.
    \item\label{lem: transpose c} Then $x_{\gamma^T}(k^T;\bfi^T)=x_\gamma(k;\bfi)^T$ for every $k\in C(\bfi)$.
  \end{enumerate}
\end{lemma}

\subsection{The columns of the exchange matrix}
For an arrow $a$, let $\bfi^{a}$ be the word obtained by adding to~$\bfi$ only the virtual letter of $a$, at the position $0$ or $L+1$; identify the chambers of $\bfi$ with chambers of $\bfi^{a}$ as above.
The \newword{virtual column} of~$a$ is $\bv_a:=\mathbf c+\bone_{t_a}$, where $\mathbf c$ is the column of $t_a$ in $\tB(\bfi^{a})$, restricted to the rows $\mcI$; by \eqref{eq: B entries},~$(\mathbf c)_{t_a}=0$ so $(\bv_a)_{t_a}=1$.
The vectors $\be_a$, $\bd_a$ and $\bv_a$ only depend on the arrow $a$ and on $\bfi$, not on the other arrows of $\gamma$; they are the vectors attached to $a$ in \cite[Section~5]{SZ}.

\begin{lemma}[{cf.\ \cite[Lemmas~5.6 and~5.7]{SZ}}]
  \label{lem: single arrow}
  Let $a:\alpha\to\beta$ be an arrow of $\gamma$, and $s\in\mcS(\gamma)$.
  \begin{enumerate}[(a)]
    \item\label{lem: single arrow a} If $a$ is a row arrow, then $(\lambda^\rr_{\bd_a},\lambda^\cc_{\bd_a})=(\beta,0)$ and $(\lambda^\rr_{\bv_a},\lambda^\cc_{\bv_a})=(-\alpha,0)$; if $a$ is a column arrow, then~$(\lambda^\rr_{\bd_a},\lambda^\cc_{\bd_a})=(0,\beta)$ and $(\lambda^\rr_{\bv_a},\lambda^\cc_{\bv_a})=(0,-\alpha)$.
    \item\label{lem: single arrow b} $(\bv_a+\bd_a)^T\,\stdOm(\bfi;s)=-\tfrac12\Kil{\alpha}{\alpha}\,(\bone_{t_a}-\be_a)^T$.
    \item\label{lem: single arrow c} $\be_a^T\bb_k=(\bd_a)_k$ for every $\bfi$-exchangeable chamber $k$, and $\be_b^T\bv_a=(\bd_b)_{t_a}$ for every arrow $b$.
  \end{enumerate}
\end{lemma}
\begin{proof}
  Let $a$ be an arrow of $\gamma_\bullet$.
  By \cite[Lemma~5.6]{SZ}, applied to the simple pair $(\{a\},0)$ or~$(0,\{a\})$, which has the same vectors $\bd_a$, $\be_a$ and~$\bv_a$, (a) holds and, for every $s\in(\mfh\wedge\mfh)^2$ and every chamber $k$,
  \begin{align}
    \label{eq: dipole Omega}
    \bd_a^T\,\stdOm(\bfi;s)\,\bone_k&=\tfrac12\Kil{\alpha}{\alpha}\,e_a(k)-\tfrac12\Kil{\beta}{\lambda^\bullet_k}-(\beta\otimes\lambda^\bullet_k)(s_\bullet),\\
    \label{eq: virtual Omega}
    \bv_a^T\,\stdOm(\bfi;s)\,\bone_k&=-\tfrac12\Kil{\alpha}{\alpha}\,\delta_{k,t_a}-\tfrac12\Kil{\alpha}{\lambda^\bullet_k}+(\alpha\otimes\lambda^\bullet_k)(s_\bullet).
  \end{align}

  (b)
  Adding  \eqref{eq: dipole Omega} and \eqref{eq: virtual Omega} gives $-\tfrac12\Kil{\alpha}{\alpha}(\delta_{k,t_a}-e_a(k))-\frac12\Kil{\alpha+\beta}{\lambda^\bullet_k}+\big((\alpha-\beta)\otimes\lambda^\bullet_k\big)(s_\bullet)$, and the last two terms cancel by \eqref{eq: system s}, as $\beta=\gamma_\bullet(\alpha)$.

  (c)
  The first identity is \cite[Lemma~3.12]{ES}.
  The second is \cite[Lemma~5.7]{SZ}, which assumes $\gamma$ simple and~$b\neq a$, but its proof applies verbatim.
  Simplicity is used there only to manage two arrows with different sides, but we take the source side for every arrow.
  The proof also covers $b=a$, as it uses \eqref{eq: dipole Omega} for~$b$ and \eqref{eq: virtual Omega} for~$a$ separately.
\end{proof}

\begin{proposition}
  \label{prop: columns}
  The columns of $\tB_\gamma(\bfi)$ are
  \begin{equation}
    \label{eq: columns}
    \bb^\gamma_\ell=\expM_\gamma^{-T}\,\bb_\ell
    \quad\text{for $\ell$ $\bfi$-exchangeable},
    \qquad
    \bb^\gamma_{t_a}=\expM_\gamma^{-T}\,(\bv_a+\bd_a)
    \quad\text{for an arrow $a$}.
  \end{equation}
\end{proposition}
\begin{proof}
  By \eqref{eq: Q inverse}, $\expM_\gamma^{-T}$ changes only the entries of a vector $\bm$ corresponding to the thawed chambers, specifically $(\expM_\gamma^{-T}\bm)_{t_a}=\bm_{t_a}-\be_a^T\bm$.

  Let $\ell$ be $\bfi$-exchangeable.
  By \cite[Lemma~3.8(a)]{ES}, its column in $\tB(\bfi^\gamma)_\mcI$ is $\bb_\ell$: adding the virtual letters changes neither the letters bounding~$\ell$ nor the pairs of consecutive positions starting at its slots.
  Its column in $\dipMat_\gamma(\bfi)$ is $-\sum_{a\in\gamma}(\bd_a)_\ell\bone_{t_a}=-\sum_{a\in\gamma}(\be_a^T\bb_\ell)\bone_{t_a}$ by \cref{lem: single arrow c}; so its column in $\tB_\gamma(\bfi)$ is~$\expM_\gamma^{-T}\bb_\ell$.

  Let $a:\alpha\to\beta$ be an arrow.
  By \cref{lem: single arrow c}, the column of $t_a$ in $\dipMat_\gamma(\bfi)$ is
  \[
    \bd_a-\sum_{b\in\gamma}(\bd_b)_{t_a}\bone_{t_b}=\bd_a-\sum_{b\in\gamma}(\be_b^T\bv_a)\bone_{t_b};
  \]
  so it remains to show that its column in $\tB(\bfi^\gamma)_\mcI$ is~${\bv_a-\sum_{b\in\gamma}(\be_b^T\bd_a)\bone_{t_b}}$.
  By \cref{lem: transpose}, replacing $\bfi$ and~$\gamma$ by~$\bfi^T$ and~$\gamma^T$ swaps row and column arrows and preserves, up to relabeling, every term of the claim.
  For the columns~$\bb_\ell$ and~$\bv_a$, apply \cref{lem: transpose a} to $\bfi$ and to~$\bfi^a$.
  The dipoles are preserved, as the sign of the inversion letter and the order of its two chambers both change.
  So we may assume that $a$ is a row arrow.
  The word $\bfi^\gamma$ is obtained from $\bfi^a$ by adding the virtual letters of the arrows $b\neq a$, and by definition the column of $t_a$ in $\tB(\bfi^a)$, restricted to the rows $\mcI$, is $\bv_a-\bone_{t_a}$.
  Let $\zeta:=\alpha^*$ be the level of~$t_a$.
  By \eqref{eq: B entries}, the column of $t_a$, in either word, depends only on the letters bounding $t_a$ and on the pairs $p<p'$ consecutive in some $M_{\zeta'\zeta}$ with $p$ a slot of $t_a$, hence $p\ge1$, as $t_a$ lies to the right of the last letter of~$\bfi$ at the level $\zeta$.
  The virtual letters of the column arrows are at positions $\le0$, so they play no role.
  The virtual letter of a row arrow $b:\alpha'\to\beta'$ other than~$a$ is at the level $\zeta':={\alpha'}^*$, which differs from $\zeta$ as $a$ and $b$ are arrows of the same BD map; so the letters bounding $t_a$ do not change, and this virtual letter changes the pairs only if it lies between $\bfi$ and the virtual letter of~$a$, i.e.\ by \cref{def: BD word seed b} if $p_b>p_a$.

  In that case let $p$ be the last position of $M_{\zeta'\zeta}$ in $\bfi$, so that $c_{\zeta'}(p)=t_b$, and let $q_b<q_a$ be the positions of the virtual letters of $b$ and $a$ in $\bfi^\gamma$.
  In $\bfi^a$ the position $p$ is followed in $M_{\zeta'\zeta}$ by the virtual letter of $a$; in $\bfi^\gamma$ this pair is split into the pairs $p<q_b$ and $q_b<q_a$.
  The row $c_{\zeta'}(q_b)$ of the second one is beyond the virtual letter of $b$, so not in $\mcI$.
  In the first one, $\varphi_{\zeta'\zeta}(q_b)=1$ replaces $\varphi_{\zeta'\zeta}(q_a)=-1$, as both virtual letters are negative; so the entry at $t_b$ changes by
  $-\zeta({\zeta'}^\vee)=-\alpha({\alpha'}^\vee)=-\beta({\beta'}^\vee)$, as $*$ is a diagram automorphism and $\gamma_\rr$ an isometry.
  So the column of $t_a$ in $\tB(\bfi^\gamma)_\mcI$ is
  \[
    \bv_a-\bone_{t_a}-\sum_{p_b>p_a}\beta({\beta'}^\vee)\bone_{t_b},
  \]
  the sum running over the row arrows $b:\alpha'\to\beta'$ with $p_b>p_a$.

  It remains to show that $\be_a^T\bd_a=1$, that $\be_b^T\bd_a=\beta({\beta'}^\vee)$ for a row arrow $b:\alpha'\to\beta'$ with $p_b>p_a$, and that $\be_b^T\bd_a=0$ for every other arrow $b\neq a$.
  We check this with \cref{lem: sign}.
  As $a$ is a row arrow,~$\bd_a=\bone_{\lch_{p_a}}-\bone_{\rch_{p_a}}$, with $\lambda^\rr_{\bd_a}=\beta$, and~${\lambda^\rr_{\lch_{p_a}}(\beta^\vee)=1=-\lambda^\rr_{\rch_{p_a}}(\beta^\vee)}$, so $\be_a^T\bd_a=1$.
  Let $b:\alpha'\to\beta'$ be a row arrow other than~$a$.
  If $p_b>p_a$, both chambers of the inversion letter of $a$ have a slot $\le p_b-1$, so~$e_b(k)=\lambda^\rr_k({\beta'}^\vee)$ for both of them, and $\be_b^T\bd_a=\lambda^\rr_{\bd_a}({\beta'}^\vee)=\beta({\beta'}^\vee)$.
  If $p_b<p_a$, both have a slot $\ge p_b$, so $\be_b$ vanishes at both.
  For a column arrow $b$, $\be_b$ depends on the column weight, which is the same at the two chambers of the inversion letter of~$a$; so $\be_b^T\bd_a=0$.
\end{proof}

\subsection{Properties (i), (iii), (iv) and (v)}
For $\xi=(\xi_{\rr},\xi_{\cc})\in\mfh_\gamma$ let $\partial_\xi:=\partial^\rr_{\xi_{\rr}}+\partial^\cc_{\xi_{\cc}}$, the infinitesimal action of $\mcH_\gamma$, and for $\Xi=\sum_u\xi_u\otimes\eta_u\in\bigwedge^2\mfh_\gamma$ let $\toric_\Xi(f,g):=\sum_u\partial_{\xi_u}f\,\partial_{\eta_u}g$.

\begin{theorem}
  \label{thm: structure}
  Let $\gamma$ be an aperiodic BD pair of $\mcG$.
  \begin{enumerate}[(a)]
    \item\label{thm: structure a} The BD word seeds $\Sigma_\gamma(\bfi)$ of all double reduced words $\bfi$ are mutation equivalent, up to relabeling.
    We write $\mcC_\gamma$ for the cluster structure on $\mcG$ which they define, and $\oA_\gamma$ for its upper cluster algebra.
    \item\label{thm: structure b} For every $s\in\mcS(\gamma)$, the extended cluster $\bx_\gamma(\bfi)$ is log-canonical for $\{\cdot,\cdot\}_{\gamma,s}$ with coefficient matrix~$\Omega_\gamma(\bfi;s):=\expM_\gamma\,\stdOm(\bfi;s)\,\expM_\gamma^T$, and \eqref{eq: compatibility} holds with $\kappa_k=-\tfrac12\Kil{\zeta}{\zeta}$ for $k\in\mcI_\ex$ at the level ${\zeta}$.
    So $\mcC_\gamma$ has the properties (i) and (iv).
    \item\label{thm: structure c} Property (iii) holds: every element of $\bx_\gamma(\bfi)$ is homogeneous for the action of $\mcH_\gamma$, and this action is a global toric action on $\mcC_\gamma$ of rank $\dim\mfh_\gamma=|\mcI_\fr|$.
    \item\label{thm: structure d} Property (v) holds: a Poisson bracket on $\bbC(\mcG)$ is compatible with $\mcC_\gamma$ if and only if it is of the form
    \[
      q\{\cdot,\cdot\}_{\gamma,s}+\toric_\Xi,
      \qquad
      q\in\bbC,\quad s\in\mcS(\gamma),\quad \Xi\in\textstyle\bigwedge^2\mfh_\gamma.
    \]
  \end{enumerate}
\end{theorem}
\begin{proof}
  (a) is \cite[Corollary~3.16]{ES}, as $h_\gamma$ is birational by \cref{thm: birational}.

  (b)
  By \eqref{eq: Phi Q}, the functions $x_\gamma(k;\bfi)\circ h_\gamma=\Phi_\gamma(k;\bfi)$ are monomials in the minors $\Delta(\ell;\bfi)$, with exponent matrix $\expM_\gamma$.
  The minors are log-canonical for $\{\cdot,\cdot\}_{(0,0),s}$ with coefficient matrix $\stdOm(\bfi;s)$, so by the Leibniz rule the monomials $\Phi_\gamma(k;\bfi)$ are log-canonical with coefficient matrix $\expM_\gamma\stdOm(\bfi;s)\expM_\gamma^T=\Omega_\gamma(\bfi;s)$.
  As by \cref{thm: birational} $h_\gamma$ is a birational Poisson map from $(\mcG,\{\cdot,\cdot\}_{(0,0),s})$ to $(\mcG,\{\cdot,\cdot\}_{\gamma,s})$, the cluster variables $x_\gamma(k;\bfi)$ are log-canonical for $\{\cdot,\cdot\}_{\gamma,s}$ with the same coefficient matrix.
  By \cref{prop: columns}, \eqref{eq: BFZ compatibility}, \cref{lem: single arrow b} and \eqref{eq: Q inverse},
  \[
    (\bb^\gamma_\ell)^T\Omega_\gamma(\bfi;s)=\bb_\ell^T\,\stdOm(\bfi;s)\,\expM_\gamma^T=-\tfrac12\Kil{\zeta}{\zeta}(\expM_\gamma\bone_\ell)^T=-\tfrac12\Kil{\zeta}{\zeta}\bone_\ell^T
  \]
  for an $\bfi$-exchangeable chamber $\ell$ at the level ${\zeta}$, and
  \[
    (\bb^\gamma_{t_a})^T\Omega_\gamma(\bfi;s)=(\bv_a+\bd_a)^T\stdOm(\bfi;s)\,\expM_\gamma^T=-\tfrac12\Kil{\alpha}{\alpha}\big(\expM_\gamma(\bone_{t_a}-\be_a)\big)^T=-\tfrac12\Kil{\alpha}{\alpha}\bone_{t_a}^T
  \]
  for an arrow $a:\alpha\to\beta$.
  By \cref{sec: cluster conventions}, the bracket is compatible with $\mcC_\gamma$ and $\tB_\gamma(\bfi)$ has full rank, hence so do all exchange matrices of~$\mcC_\gamma$; the number of frozen variables is $|\mcI_\fr|=2r-|\Gamma_{\rr}|-|\Gamma_{\cc}|$, as the $2r$ end chambers $c_{\zeta}(0)$, $c_{\zeta}(L)$ include one thawed chamber for each arrow, and these are different.

  (c)
  The monomials $\Phi_\gamma(k;\bfi)$ are $\mcH$-homogeneous, and $h_\gamma$ is $\mcH_\gamma$-equivariant by \cref{prop: h properties a}; so $x_\gamma(k;\bfi)$ is homogeneous for $\mcH_\gamma$, of weight the restriction to $\mfh_\gamma$ of the bidegree of $\Phi_\gamma(k;\bfi)$.
  Let $\wtM$ be the matrix whose rows are the bidegrees $(\lambda^\rr_k,\lambda^\cc_k)\in\mfh^*\oplus\mfh^*$ of the minors $\Delta(k;\bfi)$; the matrix $\wtM'$ of the weights of~$\bx_\gamma(\bfi)$ is the restriction of $\expM_\gamma\wtM$ to $\mfh_\gamma$.
  By \cref{prop: columns}, the rows of $\tB_\gamma(\bfi)^T\expM_\gamma\wtM$ are the pairs~$(\lambda^\rr_\bm,\lambda^\cc_\bm)$ for~$\bm=\bb_\ell$ and~$\bm=\bv_a+\bd_a$.
  The first ones vanish by \eqref{eq: homogeneity}, and the second ones are $(\beta-\alpha,0)$ or~$(0,\beta-\alpha)$ for an arrow $a:\alpha\to\beta$ of $\gamma_{\rr}$ or of $\gamma_{\cc}$, by \cref{lem: single arrow a}; these vanish on $\mfh_\gamma$.
  So $\tB_\gamma(\bfi)^T\wtM'=0$, and the action is a global toric action.

  Let $(\xi_{\rr},\xi_{\cc})\in\mfh\oplus\mfh$ pair to zero with all the rows of $\wtM$.
  Then the vector field~$\partial^\rr_{\xi_{\rr}}+\partial^\cc_{\xi_{\cc}}$ kills the minors $\Delta(k;\bfi)$, hence $\bbC(\mcG)$, which they generate.
  So it vanishes: its value~$\xi_{\rr}U+U\xi_{\cc}$ at $U$ is $0$ for all~$U\in\mcG$.
  For $U=1$ this gives $\xi_{\rr}=-\xi_{\cc}$, so $\mathrm{Ad}_U\xi_{\cc}=\xi_{\cc}$ for all $U\in\mcG$; as $\mfg$ is simple, $\xi_{\cc}=0$, and then~$\xi_{\rr}=0$.
  So the rows of $\wtM$, hence those of $\expM_\gamma\wtM$, span $\mfh^*\oplus\mfh^*$, and their restrictions span $\mfh_\gamma^*$, of dimension~${2r-|\Gamma_{\rr}|-|\Gamma_{\cc}|=|\mcI_\fr|}$.

  (d)
  This is \cite[Theorem~9.1]{ES} for $\mcC_\gamma$ and the seed $\Sigma_\gamma(\bfi)$, whose three hypotheses hold: the first one by (b), the second one by (c), and the third one by \cite[Lemma~3.17]{ES}.
\end{proof}

\section{Deleting an initial arrow}
\label{sec: deletion}
Throughout this section $a:\alpha\to\beta$ is an initial arrow of $\gamma$, $\delta:=\gamma\setminus\{a\}$, and $\bfi$ a double reduced word.
The arrows of $\delta$ are those of $\gamma$ different from $a$, with the same thawed chambers, inversion letters, exponents, dipoles and virtual columns.
Let $\mcI_\ex$ be the set of exchangeable indices of $\Sigma_\gamma(\bfi)$, so that~$\mcI_\ex\setminus\{t_a\}$ is that of~$\Sigma_\delta(\bfi)$, as $t_a$ is not thawed for~$\delta$.
As $a$ is initial, no arrow of~$\gamma$ is sent to~$a$ by the alternating map; so \cref{lem: thawed exponents} for~$\gamma$, and \cref{prop: h properties b} for $\gamma$ and~$\delta$, give
\begin{equation}
  \label{eq: Phi initial}
  x_\gamma(t_a;\bfi)=\Phi_\gamma(t_a;\bfi)=\Delta_a=\Phi_\delta(t_a;\bfi)=x_\delta(t_a;\bfi).
\end{equation}
We compare the two seeds through the automorphism $S_a$ of $\mcG_a$ of \cref{prop: deletion}, for which $h_\gamma=S_a\circ h_\delta$.

\begin{proposition}
  \label{prop: rescaling}
  \leavevmode
  \begin{enumerate}[(a)]
    \item\label{prop: rescaling a} The entry of $\expM_\delta\be_a$ at $t_a$ is $0$, and $\expM_\gamma=\expM_\delta+\expM_\delta\be_a\bone_{t_a}^T$.
    \item\label{prop: rescaling b} For every $k\in\mcI$,
    \[
      \Phi_\gamma(k;\bfi)=\Phi_\delta(k;\bfi)\,\Delta_a^{(\expM_\delta\be_a)_k}
      \qquad\text{and}\qquad
      x_\gamma(k;\bfi)\circ S_a=x_\delta(k;\bfi)\,\Delta_a^{(\expM_\delta\be_a)_k} .
    \]
    \item\label{prop: rescaling c} For every $k\in\mcI_\ex\setminus\{t_a\}$, the columns $\bb^\gamma_k$ and $\bb^\delta_k$ agree outside $t_a$, and $b^\gamma_{t_ak}=b^\delta_{t_ak}-\be_a^T\expM_\delta^T\bb^\delta_k$.
    \item\label{prop: rescaling d} For every $k\in\mcI_\ex\setminus\{t_a\}$, if $x'_k$ and $x''_k$ are the variables obtained by mutating $\Sigma_\gamma(\bfi)$ and $\Sigma_\delta(\bfi)$ at~$k$, then $x'_k\circ S_a=x''_k\,\Delta_a^{m}$ for some $m\in\bbZ$.
  \end{enumerate}
\end{proposition}
\begin{proof}
  (a)
  By definition $N_\gamma=N_\delta+\be_a\bone_{t_a}^T$, i.e.\ $\expM_\gamma^{-1}=\expM_\delta^{-1}-\be_a\bone_{t_a}^T$.
  As $a$ is initial, $e_b(t_a)=0$ for every arrow $b$ by \cref{lem: thawed exponents}, so $\bone_{t_a}^TN_\delta=0$ and, by \eqref{eq: Q},
  \begin{equation}
    \label{eq: row of Q}
    \bone_{t_a}^T\expM_\delta=\bone_{t_a}^T=\bone_{t_a}^T\expM_\delta^{-1}.
  \end{equation}
  Then $\bone_{t_a}^T\expM_\delta\be_a=e_a(t_a)=0$, by \cref{lem: thawed exponents}, as the alternating map has no fixed points, and
  \[
    (\expM_\delta+\expM_\delta\be_a\bone_{t_a}^T)\,\expM_\gamma^{-1}=(\expM_\delta+\expM_\delta\be_a\bone_{t_a}^T)(\expM_\delta^{-1}-\be_a\bone_{t_a}^T)=1+\expM_\delta\be_a\bone_{t_a}^T-\expM_\delta\be_a\bone_{t_a}^T-e_a(t_a)\,\expM_\delta\be_a\bone_{t_a}^T=1;
  \]
  so $\expM_\gamma=\expM_\delta+\expM_\delta\be_a\bone_{t_a}^T$.

  (b)
  The first identity is (a) and \eqref{eq: Phi Q}, as $\Delta(t_a;\bfi)=\Delta_a$.
  Composing it with $h_\delta^{-1}$ gives the second one, as $\Phi_\gamma(k;\bfi)\circ h_\delta^{-1}=x_\gamma(k;\bfi)\circ S_a$ and $\Delta_a\circ h_\delta^{-1}=\Delta_a$.

  (c)
  By \cref{prop: columns}, $\bb^\gamma_k$ and $\bb^\delta_k$ are the images under $\expM_\gamma^{-T}$ and $\expM_\delta^{-T}$ of the same vector $\bm=\expM_\delta^T\bb^\delta_k$, which is $\bb_k$ or $\bv_{a'}+\bd_{a'}$ for an arrow $a'\neq a$.
  By \eqref{eq: Q inverse}, $\bb^\gamma_k-\bb^\delta_k=\expM_\gamma^{-T}\bm-\expM_\delta^{-T}\bm=-(\be_a^T\bm)\,\bone_{t_a}$.

  (d)
  Write $x_\ell:=x_\delta(\ell;\bfi)$, so that $x_{t_a}=\Delta_a$.
  By (b) and \eqref{eq: exchange},
  \[
    x'_k\circ S_a=\frac{\Delta_a^{-(\expM_\delta\be_a)_k}}{x_k}\Big(\prod_\ell\big(x_\ell\Delta_a^{(\expM_\delta\be_a)_\ell}\big)^{[b^\gamma_{\ell k}]_+}+\prod_\ell\big(x_\ell\Delta_a^{(\expM_\delta\be_a)_\ell}\big)^{[-b^\gamma_{\ell k}]_+}\Big).
  \]
  By (c), $\bb^\gamma_k$ and $\bb^\delta_k$ agree outside $t_a$; so the two monomials in the sum are
  \[
    \Delta_a^{m_+}\prod_{\ell\neq t_a}x_\ell^{[b^\delta_{\ell k}]_+}\quad\text{and}\quad\Delta_a^{m_-}\prod_{\ell\neq t_a}x_\ell^{[-b^\delta_{\ell k}]_+},
  \]
  where $m_\pm=[\pm b^\gamma_{t_ak}]_++\sum_\ell(\expM_\delta\be_a)_\ell[\pm b^\delta_{\ell k}]_+$, as $\bone_{t_a}^T\expM_\delta\be_a=0$.
  Then $m_+-m_-=b^\gamma_{t_ak}+\be_a^T\expM_\delta^T\bb^\delta_k$, which is~$b^\delta_{t_ak}$ by (c) again.
  Hence their sum is a power of $\Delta_a$ times $\prod_\ell x_\ell^{[b^\delta_{\ell k}]_+}+\prod_\ell x_\ell^{[-b^\delta_{\ell k}]_+}=x_kx''_k$.
\end{proof}

By \cref{prop: deletion}, \cite[Proposition~3.7]{Vol25} and \cref{prop: rescaling b} and~\itemcref{prop: rescaling c}, the map $f\mapsto f\circ S_a$ is a quasi-isomorphism with marked index $t_a$ in the sense of \cite[Definition~3.5]{Vol25}; by \cref{thm: complete} below it is birational in the sense of \cite[Definition~3.11]{Vol25}.
Instead of checking the further hypotheses of \cite[Propositions~4.5 and~4.9, with Remark~4.10 for the latter]{Vol25}, which would give the identity $\oA_\gamma=\bbC[\mcG]$ from~$\oA_\delta=\bbC[\mcG]$, we treat the mutation at $t_a$ directly in \cref{prop: chart}.

\begin{proposition}
  \label{prop: localized}
  Let $\bx:=\bx_\gamma(\bfi)$.
  If $\oA_\delta=\bbC[\mcG]$, then
  \[
    \mcL(\bx)\cap\bigcap_{k\in\mcI_\ex\setminus\{t_a\}}\mcL(\mu_k(\bx))=\bbC[\mcG]\big[\Delta_a^{-1}\big].
  \]
\end{proposition}
\begin{proof}
  Let $\bx_\delta:=\bx_\delta(\bfi)$.
  In $\bx$ and in the $\mu_k(\bx)$ for $k\neq t_a$, the variable $\Delta_a$ is exchangeable, so it is inverted in the rings on the left hand side; in $\bx_\delta$ and in the $\mu_k(\bx_\delta)$ it is frozen.
  By \cref{prop: rescaling b} and~\itemcref{prop: rescaling d}, composition with $S_a$ maps each variable of $\bx$, resp.\ of $\mu_k(\bx)$, to the corresponding variable of $\bx_\delta$, resp.\ of~$\mu_k(\bx_\delta)$, times a power of $\Delta_a$, and fixes $\Delta_a$.
  Therefore it maps $\mcL(\bx)$ onto $\mcL(\bx_\delta)[\Delta_a^{-1}]$, and $\mcL(\mu_k(\bx))$ onto~$\mcL(\mu_k(\bx_\delta))[\Delta_a^{-1}]$ for $k\in\mcI_\ex\setminus\{t_a\}$.
  Localization commutes with finite intersections of subrings of a field, so composition with $S_a$ maps the left hand side of the statement onto the localization at $\Delta_a$ of the upper bound of $\Sigma_\delta(\bfi)$.
  By \cref{thm: structure b}, $\tB_\delta(\bfi)$ has full rank, so this upper bound is $\oA_\delta=\bbC[\mcG]$.
  Finally~$S_a$ is an automorphism of the affine variety $\mcG_a$, whose coordinate ring is $\bbC[\mcG][\Delta_a^{-1}]$; so composition with $S_a$ maps $\bbC[\mcG][\Delta_a^{-1}]$ onto itself.
\end{proof}

\section{The chart at an initial arrow}
\label{sec: chart}
In this section let $a:\alpha\to\beta$ be an initial row arrow of $\gamma$.
For a suitable word, we describe the mutation of $\bx_\gamma(\bfi)$ at~$t_a$.
The case of column arrows follows, mutatis mutandis, by transposition.

\subsection{An adapted word}
As ${\alpha}\neq {\beta}$, we have $s_{\beta}w_0(\alpha^*)=-\alpha+\alpha(\beta^\vee)\,\beta<0$, so $\len(s_{\beta}w_0s_{{\alpha}^*})=\len(w_0)-2$ and $w_0$ has a reduced word of the form $(\beta,\mathbf n,\alpha^*)$.
We fix such a word and a reduced word $\mathbf w$ for $w_0$.
For the rest of this section, $\bfi$ is the double reduced word
\begin{equation}
  \label{eq: adapted word}
  (\beta^-,\,\mathbf w^+,\,\mathbf n^-,\,(\alpha^*)^-).
\end{equation}
We call \eqref{eq: adapted word} an adapted word, following \cite{SZ}: for $\gamma=(\{a\},0)$, it is the word of \cite[Lemma~6.4]{SZ}, which is adapted to~$a$ in the sense of \cite[Definition~6.3]{SZ}, and the mutation at~$t_a$, followed by a swap of labels, is the change of side of \cite[Theorem~6.6(a)]{SZ}.
The first letter $\beta^-$ of \eqref{eq: adapted word} is the negative letter with root $\beta$, i.e.\ the inversion letter of $a$, and its last letter~$(\alpha^*)^-$ has the root $u_{\le L-1}(\alpha^*)=w_0s_{\alpha^*}(\alpha^*)=\alpha$.
The chambers of these two letters, and their minors, are:
\[
  \begin{array}{c|cccc}
    \text{chamber} & \lch_1=c_{\beta}(0) & \rch_1=c_{\beta}(1) & \lch_L=c_{{\alpha}^*}(L-1) & \rch_L=c_{{\alpha}^*}(L){}=t_a\\\hline
    \text{minor} & \Delta^\tau_a=\Delta_{\varpi_{\beta},w_0\varpi_{\beta}} & \nabla^\tau_a=\Delta_{s_{\beta}\varpi_{\beta},w_0\varpi_{\beta}} & \nabla_a=\Delta_{s_{\alpha}w_0\varpi_{{\alpha}^*},\varpi_{{\alpha}^*}} & \Delta_a=\Delta_{w_0\varpi_{{\alpha}^*},\varpi_{{\alpha}^*}}
  \end{array}
\]
Here $\lch_1$ and $t_a$ are end chambers, and $\rch_1\neq \lch_L$ are $\bfi$-exchangeable, because every level carries a letter of~$\mathbf w^+$.
For these minors we follow the notation of \cite[Section~3.2]{SZ}, without the superscript~$\sigma$ of the source side.
For any chamber~$k$ we write $\Delta_k:=\Delta(k;\bfi)$.

\begin{lemma}
  \label{lem: adapted}
  For the word \eqref{eq: adapted word}, ${z}\in\bbC$ and $U\in\mcG$:
  \begin{enumerate}[(a)]
    \item\label{lem: adapted a} $\be_a=\bone_{\lch_1}$, $\bd_a=\bone_{\lch_1}-\bone_{\rch_1}$ and $\bv_a=\bone_{\rch_L}-\bone_{\lch_L}$;
    \item\label{lem: adapted b} $\Delta_k(\exp({z} F_{\alpha})U)=\Delta_k(U)$ for every chamber $k\neq \rch_L$, and $\Delta_a(\exp({z} F_{\alpha})U)=\Delta_a(U)+{z}\,\nabla_a(U)$;
    \item\label{lem: adapted c} $\Delta_k(\exp({z} E_{\beta})U)=\Delta_k(U)$ for every chamber $k\neq \lch_1$, and $\Delta^\tau_a(\exp({z} E_{\beta})U)=\Delta^\tau_a(U)+{z}\,\nabla^\tau_a(U)$;
    \item\label{lem: adapted d} $\Phi_\gamma(t_a;\bfi)=\Delta_a$ and, for every $k\neq t_a$, the minors $\Delta^\tau_a$ and $\Delta_a$ have the same exponent in $\Phi_\gamma(k;\bfi)$.
  \end{enumerate}
\end{lemma}
\begin{proof}
  The negative letters with roots $\beta$ and $\alpha$ are at the positions $1$ and $L$.
  By \cref{lem: sign}, $\lambda^\rr_k(\beta^\vee)\le0$ for every chamber $k$ with a slot $\ge1$, i.e.\ for $k\neq \lch_1$, and $\lambda^\rr_k(\alpha^\vee)\ge0$ for every chamber $k$ with a slot $\le L-1$, i.e.\ for $k\neq \rch_L$.
  Moreover $\lambda^\rr_{\lch_1}=\varpi_{\beta}$ and $\lambda^\rr_{\rch_1}=s_{\beta}\varpi_{\beta}$ pair to $1$ and $-1$ with $\beta^\vee$, and $\lambda^\rr_{\lch_L}=s_{\alpha}w_0\varpi_{{\alpha}^*}$ and~$\lambda^\rr_{\rch_L}=w_0\varpi_{{\alpha}^*}$ pair to $1$ and $-1$ with $\alpha^\vee$.

  (a)
  The first claim follows from the definition of $\be_a$, and the second from that of the dipole, as the inversion letter of $a$ is the first letter, and it is negative.
  In $\bfi^a$ the chamber $\rch_L$ has the single slot $L$, between the letter $i_L=(\alpha^*)^-$ and the virtual letter $(\alpha^*)^-$.
  By \eqref{eq: B entries}, its column restricted to $\mcI$ has the single non-zero entry $-1$ at $\lch_L$: at the level ${\alpha}^*$ the other non-zero entry lies beyond the virtual letter, and the entries at a level $\zeta\neq\alpha^*$ vanish: the only pair to consider is $(L,L+1)$, on which $\varphi_{\zeta\alpha^*}$ is constant.

  (b)
  We have $\Delta_k(\exp({z} F_{\alpha})U)=(\exp({z} E_{\alpha})v_{\lambda^\rr_k},Uv_{\lambda^\cc_k})$.
  If $k\neq\rch_L$, then $E_{\alpha}v_{\lambda^\rr_k}=0$ by \cref{sec: Lie}, so~$\Delta_k(\exp({z} F_{\alpha})U)=\Delta_k(U)$.
  If $k=\rch_L$, then $E_{\alpha}v_{\lambda^\rr_{\rch_L}}=v_{\lambda^\rr_{\lch_L}}$ and $E_{\alpha}^2v_{\lambda^\rr_{\rch_L}}=0$.
  As $\lch_L$ and $\rch_L$ have the same column weight, this gives $\Delta_a(\exp({z} F_{\alpha})U)=\Delta_a(U)+{z}\,\nabla_a(U)$.

  (c) is proved in the same way, from $\Delta_k(\exp({z} E_{\beta})U)=(\exp({z} F_{\beta})v_{\lambda^\rr_k},Uv_{\lambda^\cc_k})$.
  If $k\neq\lch_1$, then $F_{\beta}v_{\lambda^\rr_k}=0$.
  If $k=\lch_1$, then $F_{\beta}v_{\lambda^\rr_{\lch_1}}=v_{\lambda^\rr_{\rch_1}}$ and $F_{\beta}^2v_{\lambda^\rr_{\lch_1}}=0$, while $\lch_1$ and $\rch_1$ have the same column weight.

  (d)
  By (a) and \eqref{eq: Q inverse}, $\expM_\gamma(\bone_{t_a}-\bone_{\lch_1})=\bone_{t_a}$.
  For $k\neq t_a$, the entry at $k$ of this vector vanishes, and by~\eqref{eq: Phi Q} it is the exponent of $\Delta_a$ minus that of $\Delta^\tau_a$ in $\Phi_\gamma(k;\bfi)$.
  Finally $\Phi_\gamma(t_a;\bfi)=\Delta_a$ by \eqref{eq: Phi initial}.
\end{proof}

\subsection{The chart}
Let $\Tstd$ be the open subset of $\mcG$ on which the minors $\Delta_k$ for $k\in C(\bfi)$ are all non-zero.
The ring $\bbC[\mcG]$, the upper cluster algebra of the standard structure, is contained in the ring of Laurent polynomials in the $\Delta_k$; as $\bbC[\Tstd]$ is obtained from $\bbC[\mcG]$ by inverting the $\Delta_k$, this gives
\begin{equation}
  \label{eq: torus}
  \bbC[\Tstd]=\bbC\big[\Delta_k^{\pm1}\mid k\in C(\bfi)\big],
\end{equation}
and $\Tstd$ is a torus with coordinates the $\Delta_k$.
Let $\bx':=\mu_{t_a}(\bx_\gamma(\bfi))$, with variables $x'_k=x_\gamma(k;\bfi)$ for $k\neq t_a$, and $x'_{t_a}$ given by the exchange relation \eqref{eq: exchange} at $t_a$.
Let $\mcV:=\{Y\in\mcG\mid\Delta^\tau_a(Y)\neq0\}$, which contains~$\Tstd$.
Consider the regular functions
\begin{equation}
  \label{eq: D}
  \rho:=\frac{\nabla^\tau_a}{\Delta^\tau_a}\quad\text{and}\quad D:=\Delta_a+\rho\,\nabla_a
\end{equation}
on $\mcV$, and define the regular map $\psi\colon\mcV\to\mcG$ and the rational map $\chi\colon\mcG\dashrightarrow\mcG$ by
\begin{equation}
  \label{eq: Theta}
  \psi(Y):=\exp\big(\rho(Y)F_{\alpha}\big)Y
  \quad\text{and}\quad
  \chi:=h_{(\{a\},0)}^{-1}\circ \psi.
\end{equation}

\begin{lemma}
  \label{lem: flow}
  \leavevmode
  \begin{enumerate}[(a)]
    \item\label{lem: flow a} The map $\psi$ is an automorphism of $\mcV$, and $\chi$ is a birational map of $\mcG$.
    Both preserve the volume.
    \item\label{lem: flow b} For generic $Y\in\Tstd$
    \[
      \chi(Y)=\exp\Big(-\frac{\nabla_a(Y)}{D(Y)}E_{\beta}\Big)\psi(Y),
    \]
    and
    \begin{equation}
      \label{eq: minors of U}
      \Delta_a\circ\chi=D,
      \qquad
      \Delta^\tau_a\circ\chi=\frac{\Delta_a\Delta^\tau_a}{D},
      \qquad
      \Delta_k\circ\chi=\Delta_k\quad(k\neq\lch_1,t_a).
    \end{equation}
  \end{enumerate}
\end{lemma}
\begin{proof}
  (a) By \cref{lem: adapted b}, left multiplication by $\exp(zF_\alpha)$ fixes $\Delta^\tau_a$ and $\nabla^\tau_a$.
  It therefore preserves $\mcV$ and the function~$\rho$ on~$\mcV$.
  For $z\in\bbC$ put $\psi_z(Y):=\exp(z\,\rho(Y)F_\alpha)Y$ on~$\mcV$.
  These maps give an action of the additive group~$\bbC$, since $\psi_0=\mathrm{id}$ and $\rho\circ\psi_z=\rho$ gives $\psi_w\circ\psi_z=\psi_{w+z}$.
  In particular $\psi=\psi_1$ is an automorphism of~$\mcV$ with inverse $\psi_{-1}$.

  Write the pullback of $\omega$ along $\psi_z$ as~$J_z\,\omega$.
  Since $F_\alpha$ is nilpotent, $\Psi(z,Y):=(z,\psi_z(Y))$ is a regular map from $\bbC\times \mcV$ to itself, with inverse $(z,Y)\mapsto(z,\psi_{-z}(Y))$.
  The pullback of $\mathrm{d}z\wedge\omega$ along~$\Psi$ is $J_z(Y)\,\mathrm{d}z\wedge\omega$.
  Since the invariant form~$\omega$ vanishes nowhere, $J_z(Y)$ is an invertible regular function on~$\bbC\times \mcV$.
  For each~$Y\in \mcV$ it is therefore a polynomial in $z$ without zeros, hence constant and equal to~$J_0(Y)=1$.
  Thus~$\psi$ preserves the volume.
  By \cref{lem: one-sided}, $\chi$ is birational and preserves the volume.

  (b) For $n\in\mcN_+$ define $q(n)\in\bbC$ by $\pi_{\{\alpha\}}(n)=\exp(q(n)E_\alpha)$.
  We claim that the coefficient of~$v_{-\varpi_\alpha+\alpha}$ in~$nv_{-\varpi_\alpha}$ is~$q(n)$.
  Indeed, write $n=n'\,\pi_{\{\alpha\}}(n)$ with $\pi_{\{\alpha\}}(n')=1$.
  As $E_\alpha v_{-\varpi_\alpha}=v_{-\varpi_\alpha+\alpha}$ and~${E_\alpha^2v_{-\varpi_\alpha}=0}$, the vector $\pi_{\{\alpha\}}(n)v_{-\varpi_\alpha}$ is~${v_{-\varpi_\alpha}+q(n)\,v_{-\varpi_\alpha+\alpha}}$.
  The element $n'$ lies in the subgroup generated by the root subgroups of the positive roots different from~$\alpha$.
  As $\alpha$ is simple, $n'$ does not change the component of weight $-\varpi_\alpha+\alpha$.

  By \cref{lem: adapted b}, $\Delta_a\circ\psi=D$ and $\Delta_k\circ\psi=\Delta_k$ for $k\neq t_a$.
  In particular $\nabla_a\circ\psi=\nabla_a$.
  Let $Y\in\Tstd$ with~$\psi(Y)\in\mcO$; these $Y$ form a dense open subset of $\Tstd$, as $\psi$ is an automorphism of~$\mcV$.
  As $w_0\varpi_{\alpha^*}=-\varpi_\alpha$, identity~\eqref{eq: flags} for $\psi(Y)$ and the weight $\varpi_{\alpha^*}$ reads $\psi(Y)v_{\varpi_{\alpha^*}}=\Delta_a(\psi(Y))\,\nu_\rr(\psi(Y))v_{-\varpi_\alpha}$.
  We take the coefficient of $v_{-\varpi_\alpha+\alpha}=v_{s_\alpha w_0\varpi_{\alpha^*}}$ on both sides.
  On the left it is $\nabla_a(\psi(Y))$, by definition of $\nabla_a$.
  On the right it is $\Delta_a(\psi(Y))\,q(\nu_\rr(\psi(Y)))$, by the claim.
  Hence
  \[
    q\big(\nu_\rr(\psi(Y))\big)
    =\frac{\nabla_a(\psi(Y))}{\Delta_a(\psi(Y))}
    =\frac{\nabla_a(Y)}{D(Y)}.
  \]
  Let $\bgam_a$ be the homomorphism of the row BD map of the pair $(\{a\},0)$.
  It factors through $\pi_{\{\alpha\}}$, and it maps $\exp(zE_\alpha)$ to $\exp(zE_\beta)$ for $z\in\bbC$, so $\bgam_a(n)=\exp(q(n)E_\beta)$ for~$n\in\mcN_+$.
  Thus by \eqref{eq: one-sided inverse}
  \[
    \chi(Y)=\bgam_a\big(\nu_\rr(\psi(Y))\big)^{-1}\psi(Y)=\exp\Big(-\frac{\nabla_a(Y)}{D(Y)}E_\beta\Big)\psi(Y).
  \]

  By \cref{lem: adapted c}, the passage from $\psi(Y)$ to $\chi(Y)$ changes only $\Delta^\tau_a$ among the chamber minors.
  This proves \eqref{eq: minors of U}, since
  \[
    \Delta^\tau_a\circ\chi
    =\Delta^\tau_a-\frac{\nabla_a\nabla^\tau_a}{D}
    =\frac{\Delta_a\Delta^\tau_a}{D}.\qedhere
  \]
\end{proof}

Let $\vartheta:=h_\gamma\circ\chi=h_\gamma\circ h_{(\{a\},0)}^{-1}\circ\psi$.
If $\gamma=(\{a\},0)$, then $\vartheta=\psi$.

\begin{proposition}
  \label{prop: chart}
  \leavevmode
  \begin{enumerate}[(a)]
    \item\label{prop: chart a} $\vartheta$ is birational, and $f\mapsto f\circ\vartheta$ maps $\mcL^\times(\bx')$ isomorphically onto $\bbC[\Tstd]$:
    \begin{itemize}
      \item for $k\neq t_a$, $x'_k\circ\vartheta$ is the monomial $\Phi_\gamma(k;\bfi)$;
      \item $x'_{t_a}\circ\vartheta=\Delta_a^{-1}\prod_k\Phi_\gamma(k;\bfi)^{[b^\gamma_{kt_a}]_+}$.
    \end{itemize}
    \item\label{prop: chart b} $\vartheta$ is a regular map $\Tstd\to\mcG$, and it is \'etale.
    \item\label{prop: chart c} $\Delta_a\circ\vartheta=D$.
    \item\label{prop: chart d} The image under $\vartheta$ of the divisor $\{D=0\}$ of $\Tstd$ is dense in the divisor $\{\Delta_a=0\}$ of~$\mcG$, which is irreducible.
  \end{enumerate}
\end{proposition}
\begin{proof}
  By \cref{lem: flow a} and \cref{thm: birational b}, $\vartheta$ is birational and preserves the volume.
  By \eqref{eq: minors of U} and \cref{lem: adapted d}, $\Phi_\gamma(k;\bfi)\circ\chi=\Phi_\gamma(k;\bfi)$ for $k\neq t_a$, and $\Phi_\gamma(t_a;\bfi)\circ\chi=\Delta_a\circ\chi=D$.
  As $x_\gamma(k;\bfi)\circ h_\gamma=\Phi_\gamma(k;\bfi)$, this gives $x'_k\circ\vartheta=\Phi_\gamma(k;\bfi)$ for $k\neq t_a$, and $x_\gamma(t_a;\bfi)\circ\vartheta=D$, which is (c) by \eqref{eq: Phi initial}.

  (a)
  The exchange relation at $t_a$ is
  \[
    x_\gamma(t_a;\bfi)\,x'_{t_a}=\prod_k x_\gamma(k;\bfi)^{[b^\gamma_{kt_a}]_+}+\prod_k x_\gamma(k;\bfi)^{[-b^\gamma_{kt_a}]_+}.
  \]
  Composing with $\vartheta$, by the computations in the opening of the proof we get
  \[
    D\cdot(x'_{t_a}\circ\vartheta)=\prod_k\Phi_\gamma(k;\bfi)^{[b^\gamma_{kt_a}]_+}+\prod_k\Phi_\gamma(k;\bfi)^{[-b^\gamma_{kt_a}]_+}.
  \]
  By \cref{prop: columns}, \eqref{eq: Phi Q} and \cref{lem: adapted a},
  \[
    \prod_k\Phi_\gamma(k;\bfi)^{b^\gamma_{kt_a}}=\prod_k\Delta_k^{(\bv_a+\bd_a)_k}=\frac{\Delta_a\Delta^\tau_a}{\nabla_a\nabla^\tau_a}.
  \]
  So, by \eqref{eq: D},
  \[
    D\cdot(x'_{t_a}\circ\vartheta)=\prod_k\Phi_\gamma(k;\bfi)^{[b^\gamma_{kt_a}]_+}\Big(1+\frac{\nabla_a\nabla^\tau_a}{\Delta_a\Delta^\tau_a}\Big)=\prod_k\Phi_\gamma(k;\bfi)^{[b^\gamma_{kt_a}]_+}\,\frac{D}{\Delta_a}.
  \]
  Dividing by $D$ gives the formula for $x'_{t_a}\circ\vartheta$ in (a).
  By \eqref{eq: Phi Q}, $\Phi_\gamma(k;\bfi)$ is the Laurent monomial in the~$\Delta_\ell$ whose exponent vector is the row $k$ of $\expM_\gamma$.
  As $\det\expM_\gamma=1$, these rows form a basis of $\bbZ^\mcI$, and the row~$t_a$ is~$\bone_{t_a}^T$, as in~\eqref{eq: row of Q}.
  The exponent vectors of the $x'_k\circ\vartheta$ are obtained from this basis by replacing $\bone_{t_a}^T$ with its negative plus a combination of the other rows, so they form a basis too.
  Hence the~$x'_k\circ\vartheta$ are algebraically independent, and together with their inverses they generate $\bbC[\Tstd]$ by \eqref{eq: torus}.
  This proves (a).

  (b)
  For generic $Y$, \eqref{eq: h} gives
  \[
    \vartheta(Y)=h_{(\gamma_\rr,0)}(\chi(Y))\,H_\cc(\chi(Y)).
  \]
  The map $\chi$ is not regular on $\Tstd$: by \eqref{eq: minors of U}, $\Delta^\tau_a\circ\chi$ has a pole along $\{D=0\}$.
  To show that both factors are nevertheless regular on $\Tstd$, we express them in terms of $\psi=h_{(\{a\},0)}\circ\chi$, which is regular on $\Tstd$ by \eqref{eq: Theta}.

  \emph{The first factor.}
  Let $a_1,\dots,a_n$ be the row arrows of $\gamma$ different from $a$.
  In a pair without column arrows every arrow is initial, so \cref{thm: birational a} for the pair $(\gamma_\rr,0)$ and the ordering $a,a_1,\dots,a_n$ gives
  \[
    h_{(\gamma_\rr,0)}(\chi(Y))=\big(S_{a_n}\circ\dots\circ S_{a_1}\big)(\psi(Y)),
  \]
  where $S_{a_m}$ is an automorphism of $\mcG_{a_m}$ which multiplies its argument on the left by an element of $\mcN_+$, and therefore preserves the minors $\Delta_{a_1},\dots,\Delta_{a_n}$.
  The map $\psi$ is regular on $\Tstd$, and $\Delta_{a_m}(\psi(Y))=\Delta_{a_m}(Y)\neq0$, as $\Delta_{a_m}$ is the minor of the chamber $t_{a_m}\neq t_a$.
  So $\psi(Y)\in\mcG_{a_1}\cap\dots\cap\mcG_{a_n}$, and the first factor is regular on $\Tstd$.

  \emph{The second factor.}
  As $H_\cc(U)=\bgam_\cc(\nu_\cc(U))\,\bgam_\cc^2(\nu_\cc(U))\cdots$, it suffices to show that $\nu_\cc(\chi(Y))$ is regular on~$\Tstd$, and by \eqref{eq: q from vectors} that so are the maps $Y\mapsto\Delta_{c_\zeta(0)}(\chi(Y))^{-1}\,\chi(Y)^Tv_{\varpi_\zeta}$ for $\zeta\in\Gamma$.
  By \cref{lem: flow b},~$\chi(Y)^T=\psi(Y)^T\exp(-(\nabla_a(Y)/D(Y))F_\beta)$, and $F_\beta$ kills $v_{\varpi_\zeta}$ for $\zeta\neq\beta$, and maps $v_{\varpi_\beta}$ to~$v_{s_\beta\varpi_\beta}$, which it kills.
  So, by \eqref{eq: minors of U}, their values are
  \[
    \psi(Y)^T\,\frac{v_{\varpi_\zeta}}{\Delta_{c_\zeta(0)}(Y)}\quad(\zeta\neq\beta)
    \qquad\text{and}\qquad
    \psi(Y)^T\,\frac{D(Y)\,v_{\varpi_\beta}-\nabla_a(Y)\,v_{s_\beta\varpi_\beta}}{\Delta_a(Y)\Delta^\tau_a(Y)},
  \]
  which depend regularly on~$Y\in\Tstd$.

  \emph{\'Etaleness.}
  The pullback of $\omega$ along $\vartheta$ is a rational differential form on $\Tstd$, which coincides with $\omega$, as $\vartheta$ preserves the volume.
  Both are regular on $\Tstd$, so they agree at every point; since $\omega$ vanishes nowhere, the differential of $\vartheta$ is invertible at every point of $\Tstd$.

  (d)
  The divisor $\{D=0\}$ is non-empty, as $D=\Delta_a+\rho\,\nabla_a$ and $\Delta_a$ is a coordinate of the torus $\Tstd$~\eqref{eq: torus}.
  We show that $\Delta_a$ is a prime element of $\bbC[\mcG]$.
  For $U\in\mcB_+\overline{w}\mcB_+$ the vector $Uv_{\varpi_{\alpha^*}}$ is a non-zero multiple of $v_{w\varpi_{\alpha^*}}$ plus vectors of higher weight, so $\Delta_a(U)\neq0$ if and only if $w\varpi_{\alpha^*}=w_0\varpi_{\alpha^*}$.
  Hence~$\{\Delta_a=0\}$ is a union of Bruhat cells and has pure codimension one.
  Among the cells of codimension one, those of the elements $w_0s_\zeta$ \cite[Lemma~8.3.6(i) and Theorem~8.3.8]{Spr98}, only~$\mcB_+\overline{w_0s_{\alpha^*}}\mcB_+$ lies in~$\{\Delta_a=0\}$, which is therefore its closure, an irreducible divisor.
  On this cell $\nabla_a$ does not vanish, by the same calculation, as~$w_0s_{\alpha^*}=s_\alpha w_0$.
  So by \cref{lem: adapted b} $\Delta_a$ vanishes to order one along this divisor, and if~$g\in\bbC[\mcG]$ vanishes on it, then $g/\Delta_a$ is regular in codimension one, hence regular, as $\mcG$ is normal.
  By~(c), the divisor~$\{D=0\}$ is the preimage of $\{\Delta_a=0\}$ under $\vartheta$; the restriction of the \'etale map $\vartheta$ to this preimage is \'etale, hence open, and its image is a non-empty open subset of an irreducible variety.
\end{proof}

\section{Regularity and completeness}
\label{sec: complete}

\begin{lemma}[{\cite[Lemma~2.12]{Qin24}}]
  \label{lem: frozen}
  Let $(\bx,\tB)$ be a seed and $k\in\mcI_\ex$.
  Then $\mcL(\bx)\cap\mcL^\times(\mu_k(\bx))\subseteq\mcL(\mu_k(\bx))$.
\end{lemma}
\begin{proof}
  Let $\bx':=\mu_k(\bx)$ and $N:=x_kx'_k$, the sum of two coprime monomials in the~$x'_\ell$ with~$\ell\neq k$.
  In the factorial ring $\mcL(\bx')$, the reduced denominator of an element of the intersection divides a power of $N$, by substituting $x_k=N/x'_k$, and a monomial in the frozen variables.
  As no frozen variable divides $N$, this denominator is a unit.
\end{proof}

\begin{theorem}[Property~(ii)]
  \label{thm: complete}
  Let $\gamma$ be an aperiodic BD pair of $\mcG$.
  Then $\oA_\gamma=\bbC[\mcG]$.
\end{theorem}
\begin{proof}
  We prove that $\oA_\gamma=\bbC[\mcG]$ by induction on the number of arrows of $\gamma$.
  For $\gamma=(0,0)$ this is \cite[Theorem~B.1]{QY25}.
  Otherwise let $a:\alpha\to\beta$ be an initial arrow of $\gamma$; then $\oA_\delta=\bbC[\mcG]$ for $\delta:=\gamma\setminus\{a\}$.
  By \cref{lem: transpose b} and~\itemcref{lem: transpose c}, $f\mapsto f^T$ maps the BD word seeds of $\gamma$ to those of $\gamma^T$, hence $\oA_\gamma$ onto $\oA_{\gamma^T}$; it preserves $\bbC[\mcG]$ and turns the initial column arrows of $\gamma$ into initial row arrows of $\gamma^T$.
  So we may assume that $a$ is a row arrow.
  Let $\bfi$ be the word \eqref{eq: adapted word}, $\bx:=\bx_\gamma(\bfi)$ and $\bx':=\mu_{t_a}(\bx)$.
  As $a$ is initial, $x_{t_a}=\Delta_a$ by~\eqref{eq: Phi initial}.
  As $\tB_\gamma(\bfi)$ has full rank, $\oA_\gamma$ is the upper bound of $\Sigma_\gamma(\bfi)$, and by \cref{prop: localized}
  \begin{equation}
    \label{eq: upper bound}
    \oA_\gamma=\bbC[\mcG][\Delta_a^{-1}]\cap\mcL(\bx').
  \end{equation}

  \emph{Proof of~$\supseteq$.}
  As $\vartheta$ is birational, composition with $\vartheta$ is injective on $\bbC(\mcG)$, and by \cref{prop: chart a} it maps $\mcL^\times(\bx')$ onto $\bbC[\Tstd]$.
  So a rational function $f$ on $\mcG$ lies in $\mcL^\times(\bx')$ if and only if $f\circ\vartheta\in\bbC[\Tstd]$.
  This holds for $f\in\bbC[\mcG]$, as $\vartheta$ is a regular map $\Tstd\to\mcG$ by \cref{prop: chart b}.
  As $\bbC[\mcG]\subseteq\bbC[\mcG][\Delta_a^{-1}]$, \cref{prop: localized} gives $\bbC[\mcG]\subseteq\mcL(\bx)$.
  Hence $\bbC[\mcG]\subseteq\mcL(\bx')$ by \cref{lem: frozen}, and $\bbC[\mcG]\subseteq\oA_\gamma$ by \eqref{eq: upper bound}.

  \emph{Proof of~$\subseteq$.}
  Let $f\in\oA_\gamma$.
  By \eqref{eq: upper bound}, $f=f_1/\Delta_a^m$ with $f_1\in \bbC[\mcG]$ and $m\ge0$; choose $m$ minimal, and suppose that $m>0$.
  By \cref{prop: chart a} and~\itemcref{prop: chart c}, $f_1\circ\vartheta=(f\circ\vartheta)\,D^m$ with $f\circ\vartheta\in\bbC[\Tstd]$, so $f_1\circ\vartheta$ vanishes on the divisor $\{D=0\}$ of $\Tstd$.
  By \cref{prop: chart d} and its proof, $f_1$ vanishes on $\{\Delta_a=0\}$ and is therefore divisible by $\Delta_a$, contradicting the minimality of $m$.
  So $f\in \bbC[\mcG]$.
\end{proof}

\bibliographystyle{amsalpha}
\bibliography{references}

\end{document}